\documentclass[12pt]{article}
\usepackage{amsmath,amssymb,amsthm,color,mathrsfs}
\usepackage{enumitem}
\usepackage{comment}
\usepackage{cleveref}
\usepackage[truedimen, a4paper, margin=30truemm]{geometry}

\title{Topological Lexicographic Sums and Strong Completeness of Combinations of $\mathbf{GL}$ with Extensions of $\mathbf{S4}$}
\author{Rihito Takase\footnote{Email: 206X601X@stu.kobe-u.ac.jp}
\footnote{Graduate School of System Informatics, Kobe University, 1-1 Rokkodai, Nada, Kobe 657-8501, Japan.}}
\date{}

\theoremstyle{plain}
\newtheorem{thm}{Theorem}[section]
\newtheorem{lem}[thm]{Lemma}
\newtheorem{prop}[thm]{Proposition}
\newtheorem{cor}[thm]{Corollary}
\newtheorem{fact}[thm]{Fact}
\newtheorem{cl}{Claim}
\newtheorem*{cl*}{Claim}

\theoremstyle{definition}
\newtheorem{defn}[thm]{Definition}

\newtheorem{rem}[thm]{Remark}

\crefname{thm}{Theorem}{Theorems}
\crefname{lem}{Lemma}{Lemmas}
\crefname{prop}{Proposition}{Propositions}
\crefname{cor}{Corollary}{Corollaries}
\crefname{fact}{Fact}{Facts}
\crefname{defn}{Definition}{Definitions}
\crefname{ex}{Example}{Examples}
\crefname{rem}{Remark}{Remarks}
\crefname{cl}{Claim}{Claims}
\crefname{section}{\S}{\S\S}
\crefname{appendix}{Appendix}{Appendices}
\Crefname{section}{\S}{\S\S}

\newcommand{\PF}{\mathbf{PF}}
\newcommand{\GL}{\mathbf{GL}}
\newcommand{\SF}{\mathbf{S4}}
\newcommand{\SFt}{\mathbf{S4.2}}
\newcommand{\Lcomb}[2]{#1_{#2}}
\newcommand{\GLL}{\Lcomb{\GL}{\Lambda}}
\newcommand{\Lob}{\textup{\textbf{L\"ob}}}

\newcommand{\accp}{\sqsubset}
\newcommand{\accf}{\preccurlyeq}

\newcommand{\p}{\mathsf{p}}
\newcommand{\f}{\mathsf{f}}

\newcommand{\Sub}{\mathrm{Sub}}
\newcommand{\Subb}{\overline{\Sub}}
\newcommand{\Th}{\mathrm{Th}}
\newcommand{\mc}{\mathcal}
\newcommand{\ul}{\underline}
\newcommand{\Log}{\mathrm{Log}}

\newcommand{\closure}{\mathrm{Cl}}
\newcommand{\interior}{\mathrm{Int}}
\newcommand{\der}{\mathrm{d}}
\newcommand{\dsum}{\mathrm{d}^{\oplus}}
\newcommand{\csum}{\mathrm{Cl}^{\oplus}}

\newcommand{\proj}{\pi}
\newcommand{\cluster}[1]{\mathcal{C}_{#1}}

\newcommand{\BP}{\Box_{\mathsf{p}}}
\newcommand{\DP}{\Diamond_{\mathsf{p}}}
\newcommand{\BF}{\Box_{\mathsf{f}}}
\newcommand{\DF}{\Diamond_{\mathsf{f}}}

\newcommand{\LP}{\mc L_{\p}}
\newcommand{\LF}{\mc L_{\f}}
\newcommand{\LPF}{\mc L_{\p\f}}

\newcommand{\val}{\mathrm{val}}
\newcommand{\power}{\mathcal{P}}
\newcommand{\Scat}{\mathsf{Scat}}

\newcommand{\Lsum}[2]{\textstyle\sum\nolimits^{\mathrm{lex}}_{#1} #2}

\newcommand{\U}{\mathcal{U}}

\begin{document}
\maketitle

\begin{abstract}
    We study the bimodal logics $\GLL$ combining the provability logic $\GL$ with an arbitrary extension $\Lambda$ of $\SF$, from the viewpoint of topological semantics.
    We introduce topological lexicographic sums, which generalize Shapirovsky's lexicographic sums of Kripke frames to the topological setting,
    using the derived-set operator on the base space and the closure operators on the summands.
    We prove that the completeness of $\GL$ with respect to a class of scattered spaces and the completeness of $\Lambda$ at roots combine into the completeness of $\GLL$ with respect to the topological lexicographic sums formed from the two classes.
    Moreover, $\GLL$ is strongly complete with respect to topological lexicographic sums if and only if $\Lambda$ is topologically strongly complete,
    whereas for consistent $\Lambda$ it is never strongly complete with respect to Kripke frames.
\end{abstract}

\section{Introduction}

Hamkins and L\"{o}we \cite{HL08} investigated the modality of forcing in set theory.
They embedded modal logic into $\mathrm{ZFC}$ set theory by interpreting the modal operator $\BF \varphi$ as ``$\varphi$ holds in all forcing extensions.''
The set of modal formulas that are provable in $\mathrm{ZFC}$ under this interpretation is referred to as \textit{the modal logic of forcing},
and, assuming that $\mathrm{ZFC}$ is consistent, they established that this logic is exactly $\SFt$.
Here, the subscript $\f$ in the operator $\BF$ stands for ``forcing.''

In a parallel development in the context of arithmetic,
Solovay \cite{Sol76} embedded modal logic into Peano arithmetic ($\mathrm{PA}$) by interpreting the modal operator $\BP \varphi$ as ``$\varphi$ is provable in $\mathrm{PA}$.''
The set of modal formulas that are provable in $\mathrm{PA}$ under this interpretation is called \textit{the modal logic of provability},
and he proved that it coincides with the modal logic $\GL$.
A similar result holds for $\mathrm{ZFC}$ in place of $\mathrm{PA}$, provided that $\mathrm{ZFC}$ is $\Sigma_1$-sound \cite[p.~166]{Boo93}.
Here, the subscript $\p$ in the operator $\BP$ stands for ``provability.''

Thus both modalities can be interpreted in $\mathrm{ZFC}$,
but they have largely been investigated in isolation.
To explore the interaction between these two modalities,
Kurahashi and the author \cite{KT23} studied the bimodal logic obtained by combining them.
They interpreted $\BP$ and $\BF$ as described above simultaneously,
and called the set of $\mathrm{ZFC}$-provable bimodal formulas under this interpretation \textit{the modal logic of provability and forcing}.
A bimodal logic $\PF$ was defined by combining $\GL$ for $\BP$ and $\SFt$ for $\BF$ together with the three interaction axioms
\[\BP \varphi \to \BF \BP \varphi, \qquad \DP \varphi \to \BF \DP \varphi, \qquad \BP \varphi \to \BP \BF \varphi,\]
and it was shown that, if $\mathrm{ZFC}$ is $\Sigma_1$-sound, the modal logic of provability and forcing is precisely $\PF$.
The first two axioms express that provability and consistency are not affected by forcing,
and the third formalizes the fact that every theorem of $\mathrm{ZFC}$ holds in all forcing extensions.

In \cite{KT23}, the properties of $\PF$ were investigated by means of Kripke semantics:
$\PF$ is complete with respect to the class of finite Kripke frames obtained by replacing each point of a finite $\GL$-frame with a finite rooted $\SFt$-frame.
In the terminology of Shapirovsky \cite{Sha22}, these are exactly the \emph{lexicographic sums} of $\SFt$-frames over $\GL$-frames.
Shapirovsky developed a general theory of sums and lexicographic sums of Kripke frames \cite{Sha18, Sha22},
showing in particular that many properties of the logic of sums are inherited from the logics of the indices and the summands.

In this paper we study $\PF$ from the viewpoint of topological semantics.
One of the advantages of topological semantics is that it can provide strong completeness where Kripke semantics cannot:
$\GL$ is not strongly complete with respect to Kripke frames (cf.~\cite[p.~102]{Boo93}),
but it is strongly complete with respect to the derived-set semantics on scattered spaces \cite{She98, BG14}.
We work with a generalization of $\PF$:
for an extension $\Lambda$ of $\SF$, we consider the bimodal logic $\GLL$ obtained by combining $\GL$ and $\Lambda$ with the same interaction axioms as $\PF$,
so that $\PF = \Lcomb{\GL}{\SFt}$.
Our main results are as follows.

\begin{enumerate}[label=(\arabic*)]
    \item We introduce \emph{topological lexicographic sums} $\Lsum{w \in \mathfrak{F}}{\mathfrak{G}_w}$,
    where $\mathfrak F$ and each $\mathfrak G_w$ are topological spaces.
    The modality $\DP$ is interpreted by the derived-set operator of $\mathfrak F$ lifted along the projection, and $\DF$ by the closure operator of the topological sum of the $\mathfrak G_w$.
    This generalizes lexicographic sums of $\SF$-frames over $\GL$-frames in the sense of Shapirovsky to topological semantics (\cref{prop:KripkeCase}).
    We show that $\GLL$ is valid on every topological lexicographic sum over a scattered space whose summands validate $\Lambda$ (\cref{th:Soundness}).
    \label{item:validity}
    \item If $\GL$ is complete with respect to a class $\mathcal A$ of scattered spaces and $\Lambda$ is root-complete with respect to a class $\mathcal B$ of rooted spaces that are $\Lambda$-frames,
    then $\GLL$ is complete with respect to the lexicographic sums of spaces in $\mathcal B$ over spaces in $\mathcal A$ (\cref{th:completeness}).
    In other words, the completeness of $\GLL$ is obtained by combining the completeness of $\GL$ with respect to $\mathcal A$ and that of $\Lambda$ with respect to $\mathcal B$.
    This is analogous to Shapirovsky's results on replacing summands in sums of Kripke frames \cite{Sha18}, although our proof does not rely on them.
    For $\mathcal B$ the rooted $\Lambda$-preorders, which is possible whenever $\Lambda$ is Kripke complete, we recover the Kripke completeness of $\GLL$, and for the finite ones its finite frame property (\cref{cor:KripkeCompleteness}).
    \label{item:completeness}
    \item If $\Lambda$ is consistent, then $\GLL$ is not strongly complete with respect to Kripke frames (\cref{prop:NotStrongKripke}).
    However, if $\Lambda$ is root-complete as in \ref{item:completeness} and moreover strongly complete with respect to some class of topological $\Lambda$-frames, which is the case whenever $\Lambda$ is canonical,
    then $\GLL$ is strongly complete with respect to topological lexicographic sums (\cref{th:StrongCompleteness}).
    The proof uses Shehtman's ultrabouquet construction \cite{She98}.
    In particular, $\PF$ is strongly complete with respect to its topological semantics (\cref{cor:PF}).
    Conversely, the strong completeness of $\GLL$ forces that of $\Lambda$, so this assumption on $\Lambda$ cannot be weakened (\cref{cor:Optimal}).
    \label{item:StrCompleteness}
\end{enumerate}

The paper is organized as follows.
In \cref{sc:preliminaries}, we review modal logics, neighborhood semantics, and topological semantics.
The results \ref{item:validity}, \ref{item:completeness} and \ref{item:StrCompleteness} are established in \cref{sc:combining,sc:completeness,sc:StrCompleteness}, respectively.
In \cref{Apdx:FFP}, we prove the completeness of $\GLL$ over finite $\GL$-frames (\cref{th:FiniteBase}), which is stated in \cref{sc:completeness} and is the basis of \ref{item:completeness};
the proof is a generalization of the argument for $\PF$ in \cite{KT23}.

\section{Preliminaries} \label{sc:preliminaries}

\subsection{Syntax}

\begin{defn}
    Let $\Theta$ be an index set for modal operators and $P$ a countably infinite set of propositional variables.
    The set of $\Theta$-modal formulas is defined by the grammar
    \[\varphi ::= p \mid \neg \varphi \mid \varphi \vee \varphi \mid \Diamond_{\alpha} \varphi \quad (p \in P, \: \alpha \in \Theta).\]
    We use $\wedge$, $\to$, $\leftrightarrow$, $\top$ and $\bot$ as standard abbreviations, and $\Box_\alpha \varphi$ abbreviates $\neg \Diamond_\alpha \neg \varphi$.
\end{defn}

We consider three languages:
the $\LP$-formulas ($\Theta = \{\p\}$), the $\LF$-formulas ($\Theta = \{\f\}$) and the $\LPF$-formulas ($\Theta = \{\p, \f\}$).
Following \cite{KT23}, we keep the subscripts $\p$ and $\f$ even though we do not restrict ourselves to the interpretations by provability and forcing.

\begin{defn}
    A \emph{normal $\Theta$-modal logic} is a set of $\Theta$-modal formulas that contains all propositional tautologies and
    the axiom $\mathbf{K}_{\alpha} \colon \Box_{\alpha}(\varphi \to \psi) \to (\Box_{\alpha} \varphi \to \Box_{\alpha} \psi)$ for each $\alpha \in \Theta$,
    and is closed under modus ponens, uniform substitution, and necessitation ($\varphi / \Box_\alpha \varphi$) for each $\alpha \in \Theta$.
\end{defn}

For a normal logic $L$, we write $L \vdash \varphi$ for $\varphi \in L$.
For a set $\Gamma$ of formulas, $\Gamma \vdash_L \varphi$ means that $L \vdash \bigwedge \Gamma_0 \to \varphi$ for some finite $\Gamma_0 \subseteq \Gamma$,
and $\Gamma$ is \emph{$L$-consistent} if $\Gamma \nvdash_L \bot$.
A formula $\varphi$ is $L$-consistent if $\{\varphi\}$ is.

In unimodal logics we write $\Box$ for $\Box_\alpha$.
$\GL$ is the least normal unimodal logic containing $\mathbf 4 \colon \Box \varphi \to \Box \Box \varphi$ and $\Lob \colon \Box(\Box \varphi \to \varphi) \to \Box \varphi$.
$\SF$ is the least normal unimodal logic containing $\mathbf T \colon \Box \varphi \to \varphi$ and $\mathbf 4$,
and $\SFt$ is the extension of $\SF$ by $\mathbf{.2} \colon \Diamond \Box \varphi \to \Box \Diamond \varphi$.

\begin{defn} \label{def:GLL}
    Let $\Lambda$ be a normal unimodal logic.
    The bimodal logic $\GLL$ is the least normal $\{\p, \f\}$-modal logic containing:
    \begin{enumerate}
        \item the axioms of $\GL$ formulated with $\BP$;
        \item the theorems of $\Lambda$ formulated with $\BF$;
        \item $\BP \varphi \to \BF \BP \varphi$;
        \item $\DP \varphi \to \BF \DP \varphi$;
        \item $\BP \varphi \to \BP \BF \varphi$.
    \end{enumerate}
\end{defn}

The logic $\PF$ of \cite{KT23} is $\Lcomb{\GL}{\SFt}$.
In the rest of the paper, $\Lambda$ always denotes a normal unimodal logic in the language $\LF$.

\subsection{Neighborhood semantics}

We use neighborhood semantics \cite{Pac17}, presented in the equivalent form of operators on the powerset:
a neighborhood function $N$ on $W$ corresponds to the operator $\chi_N(A) = \{w \in W \mid W \setminus A \notin N(w)\}$, and conversely.
Since all frames in this paper arise from relations or topologies, we work directly with operators.

\begin{defn}
    A \emph{$\Theta$-frame} is a structure $\mathfrak F = \langle W, (\chi_\alpha)_{\alpha \in \Theta} \rangle$,
    where $W$ is a non-empty set and $\chi_\alpha \colon \power(W) \to \power(W)$.
    A \emph{model} on $\mathfrak F$ is a pair $\langle \mathfrak F, \val \rangle$ with $\val \colon P \to \power(W)$.
    The valuation extends to all formulas by
    $\val(\neg \varphi) = W \setminus \val(\varphi)$, $\val(\varphi \vee \psi) = \val(\varphi) \cup \val(\psi)$ and $\val(\Diamond_\alpha \varphi) = \chi_\alpha(\val(\varphi))$.
    We write $\langle \mathfrak F, \val \rangle, w \Vdash \varphi$ for $w \in \val(\varphi)$.
    A formula is \emph{valid} on $\mathfrak F$ if $\val(\varphi) = W$ for every valuation $\val$.
    $\Log(\mathfrak F)$ is the set of formulas valid on $\mathfrak F$, and $\Log(\mathcal C) = \bigcap_{\mathfrak F \in \mathcal C} \Log(\mathfrak F)$ for a class $\mathcal C$.
    $\mathfrak F$ is an \emph{$L$-frame} if $L \subseteq \Log(\mathfrak F)$.
\end{defn}

An operator $\chi$ is \emph{normal} if $\chi(\emptyset) = \emptyset$ and $\chi(A \cup B) = \chi(A) \cup \chi(B)$ for all $A, B$.

\begin{lem} \label{lm:NormalOperator}
    If every $\chi_\alpha$ is normal, then $\Log(\mathfrak F)$ is a normal $\Theta$-modal logic.
    Consequently, to show that $\mathfrak F$ is an $L$-frame for a normal logic $L$, it suffices to check that the axioms of $L$ are valid on $\mathfrak F$.
\end{lem}

\begin{proof}
    A normal operator is monotone.
    For an instance of $\mathbf K_\alpha$ with formulas $\varphi, \psi$ and a valuation $\val$, put $A = \val(\neg\varphi)$ and $B = \val(\neg\psi)$.
    Since $\val(\neg(\varphi \to \psi)) = B \setminus A$, the instance is true everywhere iff $\chi_\alpha(B) \subseteq \chi_\alpha(B \setminus A) \cup \chi_\alpha(A)$,
    which follows from $B \subseteq (B \setminus A) \cup A$ by monotonicity and additivity.
    Necessitation preserves validity because $\val(\Box_\alpha \varphi) = W \setminus \chi_\alpha(\emptyset) = W$ when $\val(\varphi) = W$.
    Closure under modus ponens and substitution is immediate.
\end{proof}

\begin{defn}
    A \emph{Kripke frame} is a structure $\langle W, (R_\alpha)_{\alpha} \rangle$ with binary relations $R_\alpha$ on $W$.
    We identify it with the $\Theta$-frame $\langle W, (R_\alpha^{-1})_{\alpha} \rangle$, where, for a binary relation $R$ on $W$ and $A \subseteq W$,
    we write $R^{-1}(A) = \{w \in W \mid \exists v \in A \; (w \mathrel R v)\}$.
\end{defn}

This identification preserves truth, so the usual Kripke semantics is a special case of neighborhood semantics.
A frame $\langle X, R \rangle$ is a \emph{preorder} if $R$ is reflexive and transitive;
a preorder is \emph{rooted} if there is $r \in X$ (a \emph{root}) with $r \mathrel R x$ for all $x \in X$.
For a preorder $\langle X, R \rangle$ and $x \in X$, the subframe generated by $x$, namely the restriction to $R(x) = \{y \mid x \mathrel R y\}$, is a rooted preorder with root $x$,
and it preserves the truth of formulas at its points (see \cite[Theorem 2.7]{CZ97}).

\subsection{Topological semantics}

Let $\langle W, \tau \rangle$ be a topological space.
For $A \subseteq W$, $\closure_\tau(A)$ and $\interior_\tau(A)$ are the closure and the interior of $A$, and
\[\der_{\tau}(A) = \{w \in W \mid \forall U \in \tau \, (w \in U \Rightarrow (U \setminus \{w\}) \cap A \neq \emptyset)\}\]
is the \emph{derived set} of $A$.
Both $\closure_\tau$ and $\der_\tau$ are normal operators.
We regard $\langle W, \tau \rangle$ as the unimodal frame $\langle W, \closure_\tau \rangle$ when it interprets an extension of $\SF$,
and as $\langle W, \der_\tau \rangle$ when it interprets an extension of $\GL$.
For $O \subseteq W$, $\tau{\upharpoonright}O$ denotes the subspace topology.

\begin{lem} \label{lm:Locality}
    Let $\langle W, \tau \rangle$ be a topological space, $O \in \tau$, $w \in O$ and $A \subseteq W$.
    \begin{enumerate}
        \item $w \in \der_\tau(A) \iff w \in \der_\tau(A \setminus \{w\}) \iff w \in \der_\tau(A \cap O)$.
        \item $\der_{\tau{\upharpoonright}O}(A \cap O) = \der_\tau(A) \cap O$ and $\closure_{\tau{\upharpoonright}O}(A \cap O) = \closure_\tau(A) \cap O$.
    \end{enumerate}
    In particular, $\der_\tau(A) \cap O = \der_\tau(A \cap O) \cap O$ and $\closure_\tau(A) \cap O = \closure_\tau(A \cap O) \cap O$.
\end{lem}

\begin{proof}
    We use the following observation:
    since $O$ is open, the $\tau{\upharpoonright}O$-open sets containing $w$ are exactly the $\tau$-open sets $V$ with $w \in V \subseteq O$,
    and every $\tau$-open set $U$ containing $w$ includes such a set, namely $U \cap O$.

    (1) The first equivalence holds because $(U \setminus \{w\}) \cap A = (U \setminus \{w\}) \cap (A \setminus \{w\})$ for every $U$.
    For the second, the direction from right to left follows from $A \cap O \subseteq A$.
    Conversely, suppose $w \in \der_\tau(A)$ and let $U \in \tau$ contain $w$.
    Then $U \cap O \in \tau$ contains $w$, so $((U \cap O) \setminus \{w\}) \cap A \neq \emptyset$,
    and this set is included in $(U \setminus \{w\}) \cap (A \cap O)$.

    (2) Let $w \in O$.
    By the observation, $w \in \der_{\tau{\upharpoonright}O}(A \cap O)$ iff $(V \setminus \{w\}) \cap A \neq \emptyset$ for every $\tau$-open $V$ with $w \in V \subseteq O$
    (note that $V \cap A \cap O = V \cap A$ for such $V$).
    Again by the observation, this holds iff $(U \setminus \{w\}) \cap A \neq \emptyset$ for every $\tau$-open $U$ containing $w$, that is, iff $w \in \der_\tau(A)$.
    The argument for $\closure$ is the same, with $V \setminus \{w\}$ and $U \setminus \{w\}$ replaced by $V$ and $U$.

    Finally, applying (2) to $A$ and to $A \cap O$ gives
    $\der_\tau(A) \cap O = \der_{\tau{\upharpoonright}O}(A \cap O) = \der_\tau(A \cap O) \cap O$, and similarly for $\closure$.
\end{proof}

A space is \emph{scattered} if every non-empty subset has an isolated point (in the subspace topology).

Let $\langle W, \tau \rangle$ be a topological space and $w \in W$.
We say that $w$ is \emph{detachable in $V$} if $w \in V \in \tau$ and $V \setminus \{w\} \in \tau$,
that is, if $w$ can be removed from $V$ without destroying openness.

\begin{lem} \label{lm:Td}
    Let $\langle W, \tau \rangle$ be scattered and $w \in W$.
    Then the open sets in which $w$ is detachable form a neighborhood base of $w$.
\end{lem}

\begin{proof}
    Let $v$ be an isolated point of $\closure_\tau(\{w\})$, and let $V \in \tau$ satisfy $V \cap \closure_\tau(\{w\}) = \{v\}$.
    Since $v \in \closure_\tau(\{w\})$, the open set $V$ meets $\{w\}$, so $w \in V \cap \closure_\tau(\{w\}) = \{v\}$ and $v = w$.
    Then $V \setminus \{w\} = V \setminus \closure_\tau(\{w\})$ is open, so $w$ is detachable in $V$.
    For an arbitrary $U \in \tau$ containing $w$, the set $V \cap U$ contains $w$ and satisfies $(V \cap U) \setminus \{w\} = (V \setminus \{w\}) \cap U \in \tau$.
\end{proof}

\begin{fact} \label{fct:Topological}
    \leavevmode
    \begin{enumerate}
        \item \textup{\cite{MT44}} Every topological space $\langle X, \closure_\sigma \rangle$ is an $\SF$-frame.
        \item \textup{\cite{Sim75, Esa81}} A topological space $\langle W, \der_\tau \rangle$ is a $\GL$-frame if and only if $\langle W, \tau \rangle$ is scattered.
        Thus, for a scattered space and all $A \subseteq W$,
        $\der_\tau(\der_\tau(A)) \subseteq \der_\tau(A)$ and $\der_\tau(A) \subseteq \der_\tau(A \setminus \der_\tau(A))$,
        these inclusions being the validity of $\mathbf 4$ and $\Lob$.
    \end{enumerate}
\end{fact}

Proofs can also be found in \cite[p.~247]{CZ97} for (1) and in the survey \cite{BG14} for (2).

\begin{fact}[{see \cite[pp.~126--132]{BRV01}}] \label{fct:KripkeCorrespondence}
    A Kripke frame $\langle W, R \rangle$ is an $\SF$-frame if and only if $R$ is reflexive and transitive,
    and it is a $\GL$-frame if and only if $R$ is transitive and conversely well-founded.
\end{fact}

Kripke frames for $\SF$ and $\GL$ are special cases of topological frames.
For a preorder $\langle X, R \rangle$, let $\sigma_R$ be the \emph{Alexandroff topology} consisting of all $R$-upsets.
For a transitive and conversely well-founded relation $S$ on $I$ (which is irreflexive), let $\tau_S$ be the topology consisting of all upsets with respect to the reflexive closure of $S$.

\begin{prop} \label{prop:Alexandroff}
    \leavevmode
    \begin{enumerate}
        \item For a preorder $\langle X, R \rangle$, $\closure_{\sigma_R} = R^{-1}$.
        \item For a transitive conversely well-founded $\langle I, S \rangle$, $\der_{\tau_S} = S^{-1}$, and $\langle I, \tau_S \rangle$ is scattered.
    \end{enumerate}
\end{prop}

\begin{proof}
    (1) The least open neighborhood of $x$ is $R(x)$, and $x \in \closure_{\sigma_R}(A)$ iff $R(x) \cap A \neq \emptyset$.
    (2) The least open neighborhood of $i$ is $\{i\} \cup S(i)$, and $i \notin S(i)$, so $i \in \der_{\tau_S}(A)$ iff $S(i) \cap A \neq \emptyset$.
    Let $A \subseteq I$ be non-empty.
    Since $S$ is conversely well-founded, $A$ has an $S$-maximal element $a$.
    Then $(\{a\} \cup S(a)) \cap A = \{a\}$, so $a$ is isolated in $A$.
\end{proof}

Accordingly, we identify a preorder with its Alexandroff space,
and a transitive conversely well-founded frame $\langle I, S \rangle$, that is, a Kripke $\GL$-frame, with the scattered space $\langle I, \tau_S \rangle$.
Note that a finite Kripke $\GL$-frame is a finite strict partial order.

\begin{defn}
    A point $r$ of a topological space $\langle X, \sigma \rangle$ is a \emph{root} if $X$ is the only open set containing $r$, that is, $r \in \closure_\sigma(\{x\})$ for every $x \in X$.
    A space with a root is \emph{rooted}.
\end{defn}

A root of a preorder is a root of its Alexandroff space.
If $r$ is a root and $\langle \mathfrak X, \val \rangle, r \Vdash \BF \psi$, then $r \in \interior_\sigma(\val(\psi))$ and hence $\val(\psi) = X$.

\begin{defn}
    Let $L$ be a logic and $\mathcal C$ a class of frames.
    \begin{enumerate}
        \item $L$ is \emph{complete} with respect to $\mathcal C$ if every $L$-consistent formula is satisfiable in a model on a frame in $\mathcal C$.
        \item If $\mathcal C$ consists of rooted spaces, $L$ is \emph{root-complete} with respect to $\mathcal C$ if every $L$-consistent formula is true at a root in some model on a frame in $\mathcal C$.
        \item $L$ is \emph{strongly complete} with respect to $\mathcal C$ if every $L$-consistent set of formulas is satisfied at a point of some model on a frame in $\mathcal C$.
        \item $L$ is \emph{Kripke complete} if $L$ is complete with respect to the class of Kripke $L$-frames,
        and $L$ has the \emph{finite frame property} if $L$ is complete with respect to the class of finite Kripke $L$-frames.
    \end{enumerate}
\end{defn}

If $\Lambda \supseteq \SF$ is Kripke complete, then $\Lambda$ is root-complete with respect to the class of rooted $\Lambda$-preorders:
a consistent formula is satisfied at a point $x$ of a $\Lambda$-preorder, and the subframe generated by $x$ is a rooted $\Lambda$-preorder with root $x$.
If $\Lambda$ has the finite frame property, the same argument gives root-completeness with respect to the class of finite rooted $\Lambda$-preorders.
Recall also that $\SFt$ has the finite frame property \cite[Theorem 5.33]{CZ97} and is canonical \cite[p.~134]{HC96}.

\begin{fact}[\cite{Aba85, Bla90}] \label{fct:Ordinal}
    $\GL$ is complete with respect to $\langle \omega^\omega, \der_\tau \rangle$, where $\tau$ is the order topology on the ordinal $\omega^\omega$.
\end{fact}

Here the order topology on an ordinal $\delta$ is the topology generated by the intervals $[0, \gamma)$ and $(\beta, \gamma)$ for $\beta < \gamma \leq \delta$.
Every ordinal with the order topology is scattered.

\section{Topological lexicographic sums} \label{sc:combining}

We first recall Shapirovsky's lexicographic sum of Kripke frames, specialized to our bimodal setting.

\begin{defn}[\cite{Sha22}] \label{def:KripkeLexSum}
    Let $\langle I, S \rangle$ be a Kripke frame and $(\langle Y_i, R_i \rangle)_{i \in I}$ a family of Kripke frames.
    The \emph{lexicographic sum} $\Lsum{i \in \langle I, S \rangle}{\langle Y_i, R_i \rangle}$ is the bimodal Kripke frame
    $\langle \bigsqcup_{i \in I} Y_i, S^{\mathrm{lex}}, R \rangle$, where $\bigsqcup_{i \in I} Y_i = \bigcup_{i \in I} \{i\} \times Y_i$ and
    \[(i, x) \mathrel{S^{\mathrm{lex}}} (j, y) \iff i \mathrel S j, \qquad (i, x) \mathrel R (j, y) \iff i = j \text{ and } x \mathrel{R_i} y.\]
    The relation $S^{\mathrm{lex}}$ interprets $\DP$ and $R$ interprets $\DF$.
\end{defn}

The finite frames characterizing $\PF$ in \cite{KT23} are exactly the lexicographic sums of finite rooted $\SFt$-frames over finite $\GL$-frames.
We now generalize this construction, for $\SF$-frames over $\GL$-frames, to topological semantics.
The definition makes sense for an arbitrary base space; scatteredness of the base will be assumed only when we need the axioms of $\GL$ (\cref{th:Soundness}).

\begin{defn} \label{def:TopLexSum}
    Let $\mathfrak F = \langle W, \tau \rangle$ be a topological space and let $(\mathfrak G_w)_{w \in W}$,
    where $\mathfrak G_w = \langle X_w, \sigma_w \rangle$, be a family of (non-empty) topological spaces.
    \begin{enumerate}
        \item The underlying set is $\bigsqcup_{w \in W} X_w = \bigcup_{w \in W} \{w\} \times X_w$, with the projection $\proj_1(w, x) = w$.
        For $w \in W$, the set $\cluster{w} = \{w\} \times X_w$ is called the \emph{cluster} over $w$.
        For $A \subseteq \bigsqcup_{w} X_w$, we write $A_w = \{x \in X_w \mid (w, x) \in A\}$.
        \item $\sigma_\oplus$ is the sum topology, generated by $\{\{w\} \times U \mid w \in W,\ U \in \sigma_w\}$, and $\csum = \closure_{\sigma_\oplus}$.
        \item $\dsum \colon \power(\bigsqcup_w X_w) \to \power(\bigsqcup_w X_w)$ is defined by
        \[\dsum(A) = \proj_1^{-1}\bigl(\der_\tau(\proj_1(A))\bigr).\]
    \end{enumerate}
    The \emph{topological lexicographic sum} of $(\mathfrak G_w)_{w \in W}$ over $\mathfrak F$ is the $\{\p, \f\}$-frame
    \[\Lsum{w \in \mathfrak F}{\mathfrak G_w} = \Bigl\langle \bigsqcup_{w \in W} X_w,\ \dsum,\ \csum \Bigr\rangle,\]
    in which $\DP$ is interpreted by $\dsum$ and $\DF$ by $\csum$.
    For classes $\mathcal A$ and $\mathcal B$ of topological spaces,
    $\Lsum{\mathcal A}{\mathcal B}$ denotes the class of all $\Lsum{w \in \mathfrak F}{\mathfrak G_w}$ with $\mathfrak F \in \mathcal A$ and all $\mathfrak G_w \in \mathcal B$.
\end{defn}

We often omit parentheses around arguments of operators, writing, e.g., $\dsum\dsum A$ for $\dsum(\dsum(A))$ and $\proj_1 A$ for $\proj_1(A)$.

Unwinding the definition, $(w, x) \in \dsum(A)$ if and only if every $\tau$-open neighborhood of $w$ contains some $v \neq w$ whose cluster $\cluster{v}$ meets $A$.
Thus $\dsum$ is the derived-set operator of $\mathfrak F$ applied to clusters regarded as single units, while $\csum$ acts inside each cluster.
The following proposition shows that this construction generalizes \cref{def:KripkeLexSum} for $\SF$-frames over $\GL$-frames:
the two coincide when the base and the summands are the Alexandroff spaces of $\GL$- and $\SF$-Kripke frames, respectively.

\begin{prop} \label{prop:KripkeCase}
    Let $\langle I, S \rangle$ be a transitive conversely well-founded frame,
    and let $\langle Y_i, R_i \rangle$ be a preorder for each $i \in I$.
    Then the topological lexicographic sum of the Alexandroff spaces $\langle Y_i, \sigma_{R_i} \rangle$ over the space $\langle I, \tau_S \rangle$
    coincides, as a $\{\p,\f\}$-frame, with the Kripke lexicographic sum $\Lsum{i \in \langle I, S \rangle}{\langle Y_i, R_i \rangle}$.
\end{prop}

\begin{proof}
    By \cref{prop:Alexandroff},
    $\dsum(A) = \proj_1^{-1}(S^{-1}(\proj_1(A))) = \{(i, x) \mid \exists (j, y) \in A \; (i \mathrel S j)\} = (S^{\mathrm{lex}})^{-1}(A)$.
    The sum of Alexandroff topologies is the Alexandroff topology of the disjoint union of the preorders, so $\csum = R^{-1}$.
\end{proof}

\begin{lem} \label{lm:BasicSum}
    Let $\Lsum{w \in \mathfrak F}{\mathfrak G_w}$ be a topological lexicographic sum and $A, B \subseteq \bigsqcup_{w} X_w$.
    \begin{enumerate}
        \item $\dsum$ and $\csum$ are normal operators.
        \item $\dsum(A)$ is a union of clusters; in particular it is $\sigma_\oplus$-clopen.
        \item $(\csum(A))_w = \closure_{\sigma_w}(A_w)$ for every $w \in W$; in particular $\proj_1(\csum(A)) = \proj_1(A)$.
        \item If $B$ is a union of clusters, then $\proj_1(A \setminus B) = \proj_1(A) \setminus \proj_1(B)$.
    \end{enumerate}
\end{lem}

\begin{proof}
    (1) $\proj_1$ and $\proj_1^{-1}$ preserve unions and $\emptyset$, and $\der_\tau$ is normal; $\csum$ is a closure operator.
    (2) For every $C \subseteq W$, the set $\proj_1^{-1}(C) = \bigcup_{w \in C} \cluster{w}$ is a union of clusters, and each cluster is clopen in the sum topology.
    (3) Each $\{w\} \times X_w$ is open in $\sigma_\oplus$ and carries the topology $\sigma_w$; apply \cref{lm:Locality}.
    For the second part, note that $\closure_{\sigma_w}(A_w) \neq \emptyset$ iff $A_w \neq \emptyset$, so
    $w \in \proj_1(\csum(A)) \iff (\csum(A))_w \neq \emptyset \iff A_w \neq \emptyset \iff w \in \proj_1(A)$.
    (4) is immediate.
\end{proof}

The next lemma states that, inside a single cluster, a model on a lexicographic sum behaves like a model on the summand, with the $\DP$-subformulas acting as truth constants.

\begin{defn} \label{def:SummandModel}
    Let $\mathfrak M = \langle \Lsum{w \in \mathfrak F}{\mathfrak G_w}, \val \rangle$ be a model and $w \in W$.
    The \emph{summand model} at $w$ is $\mathfrak M_w = \langle \mathfrak G_w, \val_w \rangle$, where $\val_w(p) = \val(p)_w$.
    For an $\LPF$-formula $\varphi$, the $\LF$-formula $\varphi^{[w]}$ is defined by:
    $p^{[w]} = p$; $(\cdot)^{[w]}$ commutes with $\neg$, $\vee$ and $\DF$; and
    $(\DP \chi)^{[w]} = \top$ if $\cluster{w} \subseteq \val(\DP \chi)$, and $(\DP \chi)^{[w]} = \bot$ otherwise.
\end{defn}

By \cref{lm:BasicSum}(2), the cluster $\cluster{w}$ is either included in or disjoint from $\val(\DP\chi)$,
so $(\DP\chi)^{[w]} = \bot$ means that $\DP\chi$ is false at every point of $\cluster{w}$.

\begin{lem}[Cluster lemma] \label{lm:Cluster}
    For every $\LPF$-formula $\varphi$, every $w \in W$ and every $x \in X_w$,
    \[\mathfrak M, (w, x) \Vdash \varphi \iff \mathfrak M_w, x \Vdash \varphi^{[w]}.\]
    In particular, $\mathfrak M, (w, x) \Vdash \varphi \iff \mathfrak M_w, x \Vdash \varphi$ for every $\LF$-formula $\varphi$.
\end{lem}

\begin{proof}
    By induction on $\varphi$.
    The Boolean cases are immediate.
    If $\varphi = \DP \chi$, then, since $\cluster{w}$ is either included in or disjoint from $\val(\DP\chi)$,
    \[\mathfrak M, (w, x) \Vdash \DP\chi \iff \cluster{w} \subseteq \val(\DP\chi) \iff (\DP\chi)^{[w]} = \top \iff \mathfrak M_w, x \Vdash (\DP\chi)^{[w]},\]
    where the last equivalence holds because $(\DP\chi)^{[w]}$ is either $\top$ or $\bot$.
    If $\varphi = \DF \psi$, then by \cref{lm:BasicSum}(3) and the induction hypothesis $\val(\psi)_w = \val_w(\psi^{[w]})$,
    \begin{align*}
        (w, x) \in \csum(\val(\psi)) &\iff x \in \closure_{\sigma_w}(\val(\psi)_w) \\
        &\iff x \in \closure_{\sigma_w}(\val_w(\psi^{[w]})) \iff \mathfrak M_w, x \Vdash \DF \psi^{[w]}. \qedhere
    \end{align*}
\end{proof}

\begin{thm} \label{th:Soundness}
    Let $\mathfrak F = \langle W, \tau \rangle$ be a scattered space and $(\mathfrak G_w)_{w \in W}$ a family of topological spaces each of which is a $\Lambda$-frame.
    Then $\Lsum{w \in \mathfrak F}{\mathfrak G_w}$ is a $\GLL$-frame.
\end{thm}

\begin{proof}
    By \cref{lm:NormalOperator,lm:BasicSum}(1), it suffices to check that the axioms in \cref{def:GLL} are valid.
    Fix $A \subseteq \bigsqcup_w X_w$ and write $\der = \der_\tau$.

    \smallskip\noindent
    \emph{Theorems of $\Lambda$.}
    If $\Lambda \vdash \theta$, then $\theta$ is an $\LF$-formula valid on each $\mathfrak G_w$, so it is valid on the sum by \cref{lm:Cluster}.

    \smallskip\noindent
    \emph{Axiom $\mathbf 4$ for $\BP$}, i.e.\ $\dsum \dsum A \subseteq \dsum A$.
    Since each $X_w$ is non-empty, $\proj_1 \proj_1^{-1} = \mathrm{id}$; hence we have $\dsum\dsum A = \proj_1^{-1}\der\der\proj_1 A \subseteq \proj_1^{-1}\der\proj_1 A = \dsum A$ by \cref{fct:Topological}(2).

    \smallskip\noindent
    \emph{Axiom $\Lob$ for $\BP$}, i.e.\ $\dsum A \subseteq \dsum(A \setminus \dsum A)$.
    Since $\dsum A$ is a union of clusters (\cref{lm:BasicSum}(2)), \cref{lm:BasicSum}(4) and $\proj_1\proj_1^{-1} = \mathrm{id}$ give
    $\proj_1(A \setminus \dsum A) = \proj_1 A \setminus \proj_1\dsum A = \proj_1 A \setminus \der\proj_1 A$.
    Hence $\dsum(A \setminus \dsum A) = \proj_1^{-1}(\der(\proj_1 A \setminus \der(\proj_1 A))) \supseteq \proj_1^{-1}(\der(\proj_1 A)) = \dsum A$ by \cref{fct:Topological}(2).

    \smallskip\noindent
    \emph{Axioms $\BP \varphi \to \BF \BP \varphi$ and $\DP \varphi \to \BF \DP \varphi$.}
    These are equivalent to $\csum(\dsum A) \subseteq \dsum A$ and $\dsum A \subseteq \interior_{\sigma_\oplus}(\dsum A)$, respectively,
    and both hold since $\dsum A$ is $\sigma_\oplus$-clopen (\cref{lm:BasicSum}(2)).

    \smallskip\noindent
    \emph{Axiom $\BP \varphi \to \BP \BF \varphi$}, which is equivalent to $\dsum(\csum A) \subseteq \dsum A$.
    By \cref{lm:BasicSum}(3), $\proj_1(\csum A) = \proj_1 A$, so in fact $\dsum(\csum A) = \dsum A$.
\end{proof}

\begin{cor} \label{cor:KripkeSoundness}
    Every Kripke lexicographic sum of $\Lambda$-preorders over a transitive conversely well-founded frame is a $\GLL$-frame.
\end{cor}

\begin{proof}
    By \cref{prop:KripkeCase,th:Soundness}.
\end{proof}

\begin{rem} \label{rem:Bitopological}
    Over a scattered base, $\dsum$ is the derived-set operator of a topology, which we now describe.
    Let $\mathfrak F = \langle W, \tau \rangle$ be scattered.
    For $x \in X_w$ and $V$ an open set in which $w$ is detachable, put
    \[B(w, x, V) = \{(w, x)\} \cup \proj_1^{-1}(V \setminus \{w\}).\]
    This is the preimage $\proj_1^{-1}(V)$ with the cluster over $w$ thinned to the single point $(w, x)$.
    The thinning is what $\dsum$ asks for: whether $(w, x) \in \dsum(A)$ depends only on $\proj_1 A$ and ignores $\cluster{w}$ altogether.
    It is also harmless, because $w$ is detachable in $V$: the remaining points lie over the open set $V \setminus \{w\}$, so none of them needs $w$, and hence none needs a point of $\cluster{w}$, in its neighborhoods.

    These sets form a basis: they cover $\bigsqcup_w X_w$, and the intersection of any two of them is a union of such sets.
    To see the latter, let $(v, y) \in B(w_1, x_1, V_1) \cap B(w_2, x_2, V_2)$ and put $U_i = V_i$ when $(v, y) = (w_i, x_i)$ and $U_i = V_i \setminus \{w_i\}$ otherwise.
    Each $U_i$ is an open set containing $v$ with $\proj_1^{-1}(U_i \setminus \{v\}) \subseteq B(w_i, x_i, V_i)$,
    so applying \cref{lm:Td} to the base space gives an open $V \subseteq U_1 \cap U_2$ in which $v$ is detachable,
    and then $B(v, y, V) \subseteq B(w_1, x_1, V_1) \cap B(w_2, x_2, V_2)$.

    Let $\tau^{+}$ be the topology generated by this basis.
    The same argument, run with a single basic set, shows that the sets $B(w, x, V)$ form a neighborhood base of $(w, x)$ in $\tau^{+}$.
    Since $B(w, x, V) \setminus \{(w, x)\} = \proj_1^{-1}(V \setminus \{w\})$,
    \begin{align*}
        (w, x) \in \der_{\tau^{+}}(A)
        &\iff (V \setminus \{w\}) \cap \proj_1 A \neq \emptyset \text{ for every such } V \\
        &\iff w \in \der_\tau(\proj_1 A),
    \end{align*}
    that is, $\der_{\tau^{+}} = \dsum$.
    Since $\dsum$ validates the axioms of $\GL$ (see the proof of \cref{th:Soundness}), $\tau^{+}$ is scattered by \cref{fct:Topological}(2);
    in the Kripke case of \cref{prop:KripkeCase}, it is the topology $\tau_{S^{\mathrm{lex}}}$ of \cref{prop:Alexandroff}(2).
    Thus a topological lexicographic sum over a scattered space is the bitopological space $\langle \bigsqcup_w X_w, \tau^{+}, \sigma_\oplus \rangle$,
    with $\DP$ interpreted by the derived-set operator of $\tau^{+}$ and $\DF$ by the closure operator of $\sigma_\oplus$.
\end{rem}

\section{Completeness} \label{sc:completeness}

\subsection{Completeness over finite $\GL$-frames}

Our starting point is that the completeness of $\Lambda$ at roots transfers to $\GLL$ over finite $\GL$-frames.

\begin{thm} \label{th:FiniteBase}
    Let $\Lambda \supseteq \SF$, and let $\mathcal B$ be a class of rooted spaces that are $\Lambda$-frames such that $\Lambda$ is root-complete with respect to $\mathcal B$.
    For every $\LPF$-formula $\varphi$, the following are equivalent:
    \begin{enumerate}
        \item $\GLL \vdash \varphi$.
        \item $\varphi$ is valid on every topological lexicographic sum of members of $\mathcal B$ over a finite $\GL$-frame.
    \end{enumerate}
\end{thm}

The proof is given in \cref{Apdx:FFP}.
The construction of a finite Kripke model from maximal consistent sets restricted to finitely many formulas,
and its transformation into a lexicographic sum over a finite $\GL$-frame, follow the method of \cite{KT23}.
The clusters of the resulting model, however, need not be $\Lambda$-frames, and they have to be replaced.
In \cite{KT23} this replacement was carried out for $\SFt$ by means of finite pre-Boolean algebras;
here we redo it for an arbitrary $\Lambda$, replacing each cluster by a member of $\mathcal B$ that satisfies, at its root, a suitable translation of the theory of that cluster.
The translation replaces the $\BP$-subformulas by propositional variables, together with axioms saying that these variables are constant on the cluster;
it is at a root that such an axiom, true at a single point, forces the variable to be constant on the whole summand.
Since the translated theory is finite, root-completeness is all that is required of $\Lambda$.

Taking for $\mathcal B$ the class of rooted $\Lambda$-preorders, we recover the Kripke completeness of $\GLL$;
for $\Lambda = \SFt$ this is the characterization of $\PF$ in \cite{KT23}.

\begin{cor}[Kripke completeness of $\GLL$] \label{cor:KripkeCompleteness}
    Let $\Lambda \supseteq \SF$ be Kripke complete.
    For every $\LPF$-formula $\varphi$, the following are equivalent:
    \begin{enumerate}
        \item $\GLL \vdash \varphi$.
        \item $\varphi$ is valid on all Kripke $\GLL$-frames.
        \item $\varphi$ is valid on all Kripke lexicographic sums $\Lsum{i \in \mathfrak A}{\mathfrak Y_i}$
        where $\mathfrak A$ is a finite $\GL$-frame and each $\mathfrak Y_i$ is a rooted $\Lambda$-preorder.
    \end{enumerate}
    If $\Lambda$ moreover has the finite frame property, then the $\mathfrak Y_i$ in (3) can be taken finite;
    in particular, $\GLL$ then has the finite frame property.
\end{cor}

\begin{proof}
    $(1 \Rightarrow 2)$ is by definition, and $(2 \Rightarrow 3)$ follows from \cref{cor:KripkeSoundness}.
    For $(3 \Rightarrow 1)$, let $\mathcal B$ be the class of rooted $\Lambda$-preorders, regarded as Alexandroff spaces.
    Then $\Lambda$ is root-complete with respect to $\mathcal B$ (\cref{sc:preliminaries}),
    and by \cref{prop:KripkeCase} the frames in (3) are precisely the topological lexicographic sums of members of $\mathcal B$ over finite $\GL$-frames,
    so \cref{th:FiniteBase} applies.
    If $\Lambda$ has the finite frame property, take for $\mathcal B$ the class of finite rooted $\Lambda$-preorders instead; the resulting sums are then finite.
\end{proof}

Combined with \cref{th:Soundness}, this already yields completeness with respect to topological lexicographic sums.

\begin{cor} \label{cor:CompletenessScattered}
    Let $\Lambda \supseteq \SF$ be Kripke complete.
    Then $\GLL$ is sound and complete with respect to the class of topological lexicographic sums over scattered spaces whose summands are topological $\Lambda$-frames.
\end{cor}

\begin{proof}
    Soundness is \cref{th:Soundness}.
    For completeness, if $\GLL \nvdash \varphi$, then by \cref{cor:KripkeCompleteness} the formula $\neg\varphi$ is satisfied in a model on a Kripke lexicographic sum of rooted $\Lambda$-preorders over a finite $\GL$-frame.
    By \cref{prop:Alexandroff,prop:KripkeCase}, this frame is a topological lexicographic sum over a scattered space whose summands are topological $\Lambda$-frames.
\end{proof}

\subsection{Completeness for smaller classes} \label{sb:SmallClasses}

\Cref{cor:CompletenessScattered} concerns the class of all scattered spaces.
We now show that the base spaces and the summands can be taken from much smaller classes, for instance a single space such as the ordinal $\omega^\omega$,
as long as $\GL$ and $\Lambda$ are complete with respect to them.
The summands of the countermodel given by \cref{th:FiniteBase} are already drawn from $\mathcal B$, so only its base, a finite $\GL$-frame, has to be transferred to the prescribed class.
For this purpose we use partial p-morphisms, a variant of p-morphisms for operator frames, together with Jankov--Fine formulas.

\begin{defn}
    Let $\mathfrak G = \langle G, (\chi^{\mathfrak G}_\alpha)_{\alpha} \rangle$ and $\mathfrak F = \langle F, (\chi^{\mathfrak F}_\alpha)_{\alpha} \rangle$ be $\Theta$-frames.
    A \emph{partial p-morphism} from $\mathfrak G$ to $\mathfrak F$ is a map $f \colon D \to F$ with $D \subseteq G$ such that, for every $\alpha \in \Theta$:
    \begin{enumerate}
        \item[(R1)] $\chi^{\mathfrak G}_\alpha(A) \cap D = \chi^{\mathfrak G}_\alpha(A \cap D) \cap D$ for all $A \subseteq G$;
        \item[(R2)] $\chi^{\mathfrak G}_\alpha(f^{-1}(B)) \cap D = f^{-1}(\chi^{\mathfrak F}_\alpha(B))$ for all $B \subseteq F$.
    \end{enumerate}
    It is \emph{total} if $D = G$.
    A total surjective partial p-morphism is called a \emph{reduction} (cf.~\cite[p.~30]{CZ97}).
\end{defn}

Condition (R1) says that the points of $D$ only see $D$; for instance, by \cref{lm:Locality}, every open set satisfies (R1) for $\der_\tau$ and for $\closure_\tau$.
Condition (R2) is the operator form of the forth and back conditions of p-morphisms.

\begin{lem}[Transfer lemma] \label{lm:Transfer}
    Let $f \colon D \to F$ be a partial p-morphism from $\mathfrak G$ to $\mathfrak F$ and $\val$ a valuation on $\mathfrak F$.
    Define $\val^f(p) = f^{-1}(\val(p))$ on $\mathfrak G$.
    Then $\val^f(\varphi) \cap D = f^{-1}(\val(\varphi))$ for every formula $\varphi$.
    In particular, for every $s \in D$, $\varphi$ is true at $s$ in $\langle \mathfrak G, \val^f \rangle$ if and only if $\varphi$ is true at $f(s)$ in $\langle \mathfrak F, \val \rangle$.
\end{lem}

\begin{proof}
    By induction on $\varphi$.
    For $\neg$: $\val^f(\neg \varphi) \cap D = D \setminus f^{-1}(\val(\varphi)) = f^{-1}(F \setminus \val(\varphi))$.
    The case of $\vee$ is immediate.
    For $\Diamond_\alpha$, using (R1), the induction hypothesis and (R2):
    \[\chi_\alpha^{\mathfrak G}(\val^f(\varphi)) \cap D = \chi_\alpha^{\mathfrak G}(f^{-1}(\val(\varphi))) \cap D = f^{-1}(\chi_\alpha^{\mathfrak F}(\val(\varphi))). \qedhere\]
\end{proof}

\begin{defn}
    Let $\mathfrak F = \langle F, \chi \rangle$ be a finite unimodal frame, and take distinct propositional variables $p_u$ ($u \in F$).
    The \emph{Jankov--Fine formula} $\delta'(\mathfrak F)$ is the conjunction of
    \begin{gather*}
        \textstyle\bigvee_{u \in F} p_u, \qquad \neg(p_u \wedge p_v) \ \ (u \neq v), \\
        p_u \to \Diamond \textstyle\bigvee_{b \in B} p_b \ \ (u \in \chi(B)), \qquad p_u \to \neg\Diamond \textstyle\bigvee_{b \in B} p_b \ \ (u \notin \chi(B)),
    \end{gather*}
    where $u, v$ range over $F$ and $B$ over subsets of $F$.
    We put $\delta(\mathfrak F) = \delta'(\mathfrak F) \wedge \Box \delta'(\mathfrak F)$.
\end{defn}

Under the valuation $p_u \mapsto \{u\}$, the formula $\delta'(\mathfrak F)$ is true at every point of $\mathfrak F$.
If moreover $\chi(\emptyset) = \emptyset$, as is the case for Kripke frames, then $\val(\Box\delta'(\mathfrak F)) = F \setminus \chi(\emptyset) = F$,
so $\delta(\mathfrak F)$ is also true at every point of $\mathfrak F$.

\begin{lem}[Jankov--Fine lemma] \label{lm:JF}
    Let $\mathfrak F = \langle F, \chi^{\mathfrak F} \rangle$ be a finite unimodal frame and $\langle \mathfrak G, \val_0 \rangle$ a model on a unimodal frame $\mathfrak G = \langle G, \chi^{\mathfrak G} \rangle$.
    Suppose that $D \subseteq G$ satisfies (R1) and $D \subseteq \val_0(\delta'(\mathfrak F))$.
    For $s \in D$, let $f(s)$ be the unique $u \in F$ with $s \in \val_0(p_u)$.
    Then $f \colon D \to F$ is a partial p-morphism from $\mathfrak G$ to $\mathfrak F$.
\end{lem}

\begin{proof}
    $f$ is well defined by the first two kinds of conjuncts of $\delta'(\mathfrak F)$.
    Let $B \subseteq F$ and $s \in D$, and put $\beta = \bigvee_{b \in B} p_b$, so that $\val_0(\beta) \cap D = f^{-1}(B)$.
    Since $s \in D$, (R1) gives
    \begin{align*}
        s \in \chi^{\mathfrak G}(f^{-1}(B)) &\iff s \in \chi^{\mathfrak G}(\val_0(\beta) \cap D) \\
        &\iff s \in \chi^{\mathfrak G}(\val_0(\beta)) \iff \langle \mathfrak G, \val_0 \rangle, s \Vdash \Diamond \beta.
    \end{align*}
    Let $u = f(s)$, so that $s \Vdash p_u$.
    If $u \in \chi^{\mathfrak F}(B)$, then the conjunct $p_u \to \Diamond\beta$ of $\delta'(\mathfrak F)$ gives $s \Vdash \Diamond\beta$;
    if $u \notin \chi^{\mathfrak F}(B)$, then the conjunct $p_u \to \neg\Diamond\beta$ gives $s \nVdash \Diamond\beta$.
    Hence $s \Vdash \Diamond\beta$ iff $f(s) \in \chi^{\mathfrak F}(B)$, which is (R2) at $s$.
\end{proof}

We use the Jankov--Fine lemma for the base of a lexicographic sum, where the region $D$ is an open set.

\begin{lem} \label{lm:JFinstances}
    Let $\mathfrak A = \langle I, S \rangle$ be a finite Kripke $\GL$-frame, $\langle W, \tau \rangle$ a topological space,
    and suppose $\langle \langle W, \der_\tau \rangle, \val_0 \rangle, w_0 \Vdash \delta(\mathfrak A)$.
    Then there is an open $O \ni w_0$ such that the map $g \colon O \to I$ of \cref{lm:JF} is a partial p-morphism from $\langle W, \der_\tau \rangle$ to $\langle I, S^{-1} \rangle$.
\end{lem}

\begin{proof}
    Since $w_0 \Vdash \Box \delta'(\mathfrak A)$, i.e.\ $w_0 \notin \der_\tau(W \setminus \val_0(\delta'(\mathfrak A)))$, there is an open $O \ni w_0$ with $O \setminus \{w_0\} \subseteq \val_0(\delta'(\mathfrak A))$.
    As also $w_0 \Vdash \delta'(\mathfrak A)$, we get $O \subseteq \val_0(\delta'(\mathfrak A))$, and $O$ satisfies (R1) by \cref{lm:Locality}.
    Apply \cref{lm:JF}.
\end{proof}

The key observation is that a partial p-morphism of the base and reductions of the summands combine into a partial p-morphism of the lexicographic sum.
Similar transfer phenomena for sums of Kripke frames are studied in \cite{Sha18}.

\begin{lem}[Sums of p-morphisms] \label{lm:SumOfReductions}
    Let $\Sigma = \Lsum{w \in \mathfrak F}{\mathfrak G_w}$ and $K = \Lsum{i \in \mathfrak F'}{\mathfrak G'_i}$ be topological lexicographic sums,
    where $\mathfrak F = \langle W, \tau \rangle$, $\mathfrak G_w = \langle X_w, \sigma_w \rangle$, $\mathfrak F' = \langle I, \tau' \rangle$ and $\mathfrak G'_i = \langle Y_i, \sigma'_i \rangle$.
    Let $O \subseteq W$ and suppose:
    \begin{itemize}
        \item $g \colon O \to I$ is a partial p-morphism from $\langle W, \der_\tau \rangle$ to $\langle I, \der_{\tau'} \rangle$;
        \item for each $w \in O$, the map $h_w \colon X_w \to Y_{g(w)}$ is a reduction
        from $\langle X_w, \closure_{\sigma_w} \rangle$ to $\langle Y_{g(w)}, \closure_{\sigma'_{g(w)}} \rangle$.
    \end{itemize}
    Then $f \colon \proj_1^{-1}(O) \to \bigsqcup_{i} Y_i$, $f(w, x) = (g(w), h_w(x))$, is a partial p-morphism from $\Sigma$ to $K$.
\end{lem}

\begin{proof}
    Let $D = \proj_1^{-1}(O)$, and write $\proj_1$ also for the projection of $\bigsqcup_i Y_i$ onto $I$.
    For $B \subseteq \bigsqcup_i Y_i$ put $B_i = \{y \mid (i, y) \in B\}$.
    By the definition of topological lexicographic sums and \cref{lm:BasicSum}(3), the operators $\der_K$ and $\closure_K$ of $K$ satisfy
    $\der_K(B) = \proj_1^{-1}(\der_{\tau'}(\proj_1 B))$ and $(\closure_K(B))_i = \closure_{\sigma'_i}(B_i)$.

    \smallskip\noindent
    (R1) for $\dsum$: recall that $D = \proj_1^{-1}(O)$, so $\proj_1(A \cap D) = \proj_1 A \cap O$, and that $\proj_1^{-1}$ preserves intersections. Hence
    \begin{align*}
        \dsum(A) \cap D
        &= \proj_1^{-1}(\der_\tau \proj_1 A) \cap \proj_1^{-1}(O) && \text{(definition of $\dsum$)} \\
        &= \proj_1^{-1}(\der_\tau(\proj_1 A) \cap O) && \\
        &= \proj_1^{-1}(\der_\tau(\proj_1 A \cap O) \cap O) && \text{((R1) for $g$)} \\
        &= \proj_1^{-1}(\der_\tau\proj_1(A \cap D)) \cap \proj_1^{-1}(O) && \\
        &= \dsum(A \cap D) \cap D. && \text{(definition of $\dsum$)}
    \end{align*}

    \smallskip\noindent
    (R1) for $\csum$: since $D = \bigcup_{w \in O} \cluster{w}$, it suffices to show $(\csum(A \cap D))_w = (\csum(A))_w$ for every $w \in O$.
    For such $w$, we have $\cluster{w} \subseteq D$, so $(A \cap D)_w = A_w$. Hence, by \cref{lm:BasicSum}(3),
    \[(\csum(A \cap D))_w = \closure_{\sigma_w}((A \cap D)_w) = \closure_{\sigma_w}(A_w) = (\csum(A))_w.\]

    \smallskip\noindent
    (R2) for $\dsum$: first, we show
    \[\proj_1(f^{-1}(B)) = g^{-1}(\proj_1 B). \tag{$\ast$}\]
    Indeed, for $w \in O$, $w \in \proj_1(f^{-1}(B))$ iff $(g(w), h_w(x)) \in B$ for some $x \in X_w$,
    iff $B_{g(w)} \neq \emptyset$ (as $h_w$ is surjective), iff $g(w) \in \proj_1 B$.
    Moreover, $\proj_1 \circ f = g \circ \proj_1$ on $D$, so $\proj_1^{-1}(g^{-1}(C)) = f^{-1}(\proj_1^{-1}(C))$ for every $C \subseteq I$. Hence
    \begin{align*}
        \dsum(f^{-1}B) \cap D
        &= \proj_1^{-1}\bigl(\der_\tau(\proj_1 f^{-1}B)\bigr) \cap \proj_1^{-1}(O) && \text{(definition of $\dsum$)} \\
        &= \proj_1^{-1}\bigl(\der_\tau(\proj_1 f^{-1}B) \cap O\bigr) && \\
        &= \proj_1^{-1}\bigl(\der_\tau(g^{-1}(\proj_1 B)) \cap O\bigr) && \text{(by ($\ast$))} \\
        &= \proj_1^{-1}\bigl(g^{-1}(\der_{\tau'}(\proj_1 B))\bigr) && \text{((R2) for $g$)} \\
        &= f^{-1}\bigl(\proj_1^{-1}(\der_{\tau'}(\proj_1 B))\bigr) = f^{-1}(\der_K(B)).
    \end{align*}

    \smallskip\noindent
    (R2) for $\csum$: we compare both sides cluster by cluster.
    Since $D = \bigcup_{w \in O} \cluster{w}$ and $f^{-1}(\closure_K B) \subseteq D$, it suffices to show
    \[(\csum(f^{-1}B))_w = (f^{-1}(\closure_K B))_w \quad \text{for every } w \in O.\]
    For such $w$, $(f^{-1}B)_w = h_w^{-1}(B_{g(w)})$, so by \cref{lm:BasicSum}(3) and (R2) for $h_w$,
    \[(\csum(f^{-1}B))_w = \closure_{\sigma_w}(h_w^{-1}(B_{g(w)})) = h_w^{-1}(\closure_{\sigma'_{g(w)}}(B_{g(w)})) = (f^{-1}(\closure_K B))_w. \qedhere\]
\end{proof}

We can now prove the main result of this section.

\begin{thm} \label{th:completeness}
    Let $\Lambda \supseteq \SF$.
    Let $\mathcal A$ be a class of scattered spaces such that $\GL$ is complete with respect to $\{\langle W, \der_\tau \rangle \mid \langle W, \tau \rangle \in \mathcal A\}$,
    and let $\mathcal B$ be a class of rooted topological spaces that are $\Lambda$-frames such that $\Lambda$ is root-complete with respect to $\mathcal B$.
    Then for every $\LPF$-formula $\varphi$,
    \[\GLL \vdash \varphi \iff \varphi \text{ is valid on every frame in } \Lsum{\mathcal A}{\mathcal B}.\]
\end{thm}

\begin{proof}
    $(\Rightarrow)$ follows from \cref{th:Soundness}.
    For $(\Leftarrow)$, suppose $\GLL \nvdash \varphi$; in particular $\Lambda$ is consistent, so $\mathcal B \neq \emptyset$.
    By \cref{th:FiniteBase}, there are a finite $\GL$-frame $\mathfrak A = \langle I, S \rangle$, a family $(\mathfrak G'_i)_{i \in I}$ of members of $\mathcal B$,
    a valuation $\val_K$ and a point $(a_0, b_0)$ of the topological lexicographic sum $K = \Lsum{i \in \mathfrak A}{\mathfrak G'_i}$,
    taken over the Alexandroff space $\langle I, \tau_S \rangle$, with $\langle K, \val_K \rangle, (a_0, b_0) \Vdash \neg \varphi$.

    \smallskip\noindent
    \emph{The base.}
    The formula $\delta(\mathfrak A) \wedge p_{a_0}$ (with $\Box = \BP$) is true at $a_0$ in $\mathfrak A$, which is a $\GL$-frame, so it is $\GL$-consistent.
    Hence there are $\mathfrak F = \langle W, \tau \rangle \in \mathcal A$, a valuation and $w_0 \in W$ at which it is true.
    By \cref{lm:JFinstances} we obtain an open $O \ni w_0$ and a partial p-morphism $g \colon O \to I$ to $\langle I, S^{-1} \rangle = \langle I, \der_{\tau_S} \rangle$ (\cref{prop:Alexandroff}(2)),
    and $g(w_0) = a_0$ since $w_0 \Vdash p_{a_0}$.

    \smallskip\noindent
    \emph{The summands.}
    For $w \in O$ put $\mathfrak G_w = \mathfrak G'_{g(w)}$ and let $h_w$ be the identity map of its underlying set, which is a reduction.
    For $w \notin O$, let $\mathfrak G_w$ be an arbitrary member of $\mathcal B$.

    \smallskip\noindent
    \emph{The sum.}
    Let $\Sigma = \Lsum{w \in \mathfrak F}{\mathfrak G_w} \in \Lsum{\mathcal A}{\mathcal B}$.
    By \cref{lm:SumOfReductions}, $f(w, x) = (g(w), x)$ is a partial p-morphism from $\Sigma$ to $K$, and $f(w_0, b_0) = (a_0, b_0)$.
    By \cref{lm:Transfer}, $\langle \Sigma, \val_K^f \rangle, (w_0, b_0) \Vdash \neg \varphi$.
\end{proof}

The point of \cref{th:completeness} is that $\mathcal A$ and $\mathcal B$ may be small, even singletons.
For example, we obtain:

\begin{cor} \label{cor:Completeness}
    Let $\Lambda \supseteq \SF$ have the finite frame property.
    Then $\GLL$ is complete with respect to the class of topological lexicographic sums over the ordinal $\omega^\omega$ with the order topology whose summands are finite rooted $\Lambda$-preorders.
\end{cor}

\begin{proof}
    Apply \cref{th:completeness} with $\mathcal A = \{\omega^\omega\}$, which is possible by \cref{fct:Ordinal},
    and with $\mathcal B$ the class of finite rooted $\Lambda$-preorders, for which $\Lambda$ is root-complete (\cref{sc:preliminaries}).
\end{proof}

\begin{rem}
    In \cite{Sha18}, classes of summands are compared through their logics in the language enriched with the universal modality.
    In our setting, a similar role is played by roots:
    in a rooted $\SF$-space, $\BF$ evaluated at a root behaves as the universal modality, and this is what the root-completeness in \cref{th:FiniteBase} provides.
    We do not pursue a precise comparison with the results of \cite{Sha18} here.
\end{rem}

\section{Strong completeness} \label{sc:StrCompleteness}

We first record two conservativity properties of $\GLL$.
They are proved by the same construction, applied to a lexicographic sum with trivial summands and to one with a trivial base, respectively.

\begin{prop} \label{prop:Conservativity}
    \leavevmode
    \begin{enumerate}
        \item If $\Lambda \supseteq \SF$ is consistent, then $\GLL$ is conservative over $\GL$ for $\LP$-formulas.
        \item If $\Lambda \supseteq \SF$ is complete with respect to some class of topological $\Lambda$-frames, then $\GLL$ is conservative over $\Lambda$ for $\LF$-formulas.
    \end{enumerate}
\end{prop}

\begin{proof}
    (1) Let $\mathfrak R = \langle \{\ast\}, \{(\ast, \ast)\} \rangle$ be the one-point reflexive frame.
    By Makinson's theorem \cite{Mak71}, every consistent normal unimodal logic is valid on $\mathfrak R$ or on the one-point irreflexive frame.
    Since $\Lambda$ is consistent and contains $\Box\varphi \to \varphi$, which is not valid on the latter, $\mathfrak R$ is a $\Lambda$-frame.
    Let $\theta$ be an $\LP$-formula with $\GL \nvdash \theta$; then $\theta$ is refuted on a finite $\GL$-frame $\mathfrak A$.
    The Kripke lexicographic sum of copies of $\mathfrak R$ over $\mathfrak A$ is a $\GLL$-frame by \cref{cor:KripkeSoundness},
    and forgetting $R_\f$ yields a frame isomorphic to $\mathfrak A$; hence $\GLL \nvdash \theta$.

    (2) Let $\theta$ be an $\LF$-formula with $\Lambda \nvdash \theta$.
    By assumption, $\theta$ is refuted at a point of a topological $\Lambda$-frame $\mathfrak X$.
    The one-point space $\mathfrak O = \langle \{\ast\}, \{\emptyset, \{\ast\}\} \rangle$ is scattered, as $\der(A) = \emptyset$ for every $A \subseteq \{\ast\}$,
    so the topological lexicographic sum of $\mathfrak X$ over $\mathfrak O$ is a $\GLL$-frame by \cref{th:Soundness},
    and $\theta$ is refuted on it by \cref{lm:Cluster}; hence $\GLL \nvdash \theta$.
\end{proof}

We next observe that strong completeness fails for Kripke semantics.

\begin{prop} \label{prop:NotStrongKripke}
    Let $\Lambda \supseteq \SF$ be consistent.
    Then $\GLL$ is not strongly complete with respect to the class of its Kripke frames.
\end{prop}

\begin{proof}
    Take an $\LP$-set $\Gamma$ that is $\GL$-consistent but not satisfiable in any Kripke $\GL$-model,
    for instance $\{\DP q_0\} \cup \{\BP(q_n \to \DP q_{n+1}) \mid n \in \omega\}$ (cf.~\cite[p.~102]{Boo93}).
    By \cref{prop:Conservativity}(1), $\Gamma$ is $\GLL$-consistent.
    If $\Gamma$ were satisfied in a model on a Kripke $\GLL$-frame $\langle W, R_\p, R_\f \rangle$, then $\langle W, R_\p \rangle$ would be a Kripke $\GL$-frame satisfying $\Gamma$, a contradiction.
\end{proof}

In the rest of this section we fix $\Lambda \supseteq \SF$ and assume:
\begin{itemize}
    \item there is a class $\mathcal B$ of rooted spaces that are $\Lambda$-frames such that $\Lambda$ is root-complete with respect to $\mathcal B$;
    \item there is a class $\mathcal C$ of topological spaces that are $\Lambda$-frames such that $\Lambda$ is strongly complete with respect to $\mathcal C$.
\end{itemize}
We say that $\Lambda$ is \emph{topologically strongly complete} if the second assumption holds.
Both assumptions hold if $\Lambda$ is canonical, that is, if the canonical frame of $\Lambda$ validates $\Lambda$.
Indeed, the canonical frame is then a preorder validating $\Lambda$, and every $\Lambda$-consistent set is satisfied in the canonical model;
in particular $\Lambda$ is Kripke complete, hence root-complete with respect to the rooted $\Lambda$-preorders (\cref{sc:preliminaries}).
Regarding the canonical frame as an Alexandroff space, we may take $\mathcal C$ to consist of this single space.

\subsection{Ultrabouquets}

We adapt Shehtman's ultrabouquet construction \cite{She98} to the base spaces.

\begin{defn} \label{def:Ultrabouquet}
    Let $J$ be a non-empty set and $\U$ an ultrafilter on $J$.
    For each $j \in J$, let $\langle W_j, \tau_j \rangle$ be a scattered space and $w_j \in W_j$; assume the $W_j$ are pairwise disjoint.
    By \cref{lm:Td}, choose $V_j \in \tau_j$ in which $w_j$ is detachable, and put $O_j := V_j \setminus \{w_j\}$, which is again $\tau_j$-open.
    Let $w_\ast$ be a new point.
    The \emph{ultrabouquet} $\langle W, \tau \rangle$ is defined by $W = \{w_\ast\} \cup \bigcup_{j \in J} O_j$,
    where $U \subseteq W$ is open if and only if:
    \begin{enumerate}
        \item[(O1)] $U \cap O_j \in \tau_j$ for every $j \in J$, and
        \item[(O2)] if $w_\ast \in U$, then $\{j \in J \mid (U \cap O_j) \cup \{w_j\} \in \tau_j\} \in \U$.
    \end{enumerate}
\end{defn}

\begin{lem} \label{lm:UltrabouquetProperties}
    \leavevmode
    \begin{enumerate}
        \item $\tau$ is a topology on $W$.
        \item For each $j$, a subset of $O_j$ is $\tau$-open iff it is $\tau_j$-open. In particular, $O_j \in \tau$ and $\tau{\upharpoonright}O_j = \tau_j{\upharpoonright}O_j$.
        \item $\langle W, \tau \rangle$ is scattered.
        \item For every $T \subseteq W$,
        \[w_\ast \in \der_\tau(T) \iff \{j \in J \mid w_j \in \der_{\tau_j}(T \cap O_j)\} \in \U.\]
    \end{enumerate}
\end{lem}

\begin{proof}
    (1) Clearly $\emptyset, W \in \tau$, since $O_j \in \tau_j$ and $(W \cap O_j) \cup \{w_j\} = V_j$.
    For finite intersections, (O1) is clear, and for (O2) note $((U \cap U') \cap O_j) \cup \{w_j\} = ((U \cap O_j) \cup \{w_j\}) \cap ((U' \cap O_j) \cup \{w_j\})$ and that $\U$ is closed under intersections.
    For a union $\bigcup_k U_k$, (O1) is clear; if $w_\ast \in U_k$, then for each $j$ in the index set of (O2) for $U_k$,
    $((\bigcup_l U_l) \cap O_j) \cup \{w_j\} = ((U_k \cap O_j) \cup \{w_j\}) \cup \bigcup_l (U_l \cap O_j)$ is $\tau_j$-open, so the index set for the union is in $\U$ as well.

    (2) If $U \subseteq O_j$, then $U \cap O_m = \emptyset$ for $m \neq j$, $U \cap O_j = U$, and $w_\ast \notin U$.

    (3) Let $\emptyset \neq A \subseteq W$.
    If $A = \{w_\ast\}$, its point is isolated.
    Otherwise $A \cap O_j \neq \emptyset$ for some $j$.
    Since $\tau_j$ is scattered, there is $v \in A \cap O_j$ and $U \in \tau_j$ with $U \cap A \cap O_j = \{v\}$.
    Then $U \cap O_j$ is $\tau$-open by (2), and $(U \cap O_j) \cap A = \{v\}$.

    (4) $(\Leftarrow)$:
    Let $U$ be an open neighborhood of $w_\ast$.
    The index set of (O2) for $U$ meets $\{j \mid w_j \in \der_{\tau_j}(T \cap O_j)\}$, so there is $j$ such that $(U \cap O_j) \cup \{w_j\}$ is a $\tau_j$-open neighborhood of $w_j$ and $w_j \in \der_{\tau_j}(T \cap O_j)$.
    Hence there is $v \in (U \cap O_j) \cap T$, and $v \in U \cap T$ with $v \neq w_\ast$.

    $(\Rightarrow)$: We prove the contrapositive.
    Suppose that $\{j \mid w_j \in \der_{\tau_j}(T \cap O_j)\} \notin \U$; since $\U$ is an ultrafilter, its complement $Z = \{j \mid w_j \notin \der_{\tau_j}(T \cap O_j)\}$ belongs to $\U$.
    For $j \in Z$, choose $Q_j \in \tau_j$ with $w_j \in Q_j \subseteq V_j$ and $Q_j \cap T \cap O_j = \emptyset$ (recall $w_j \notin O_j$); for $j \notin Z$, let $Q_j = \emptyset$.
    Put $U = \{w_\ast\} \cup \bigcup_{j \in J} (Q_j \setminus \{w_j\})$.
    Then $U \cap O_j = Q_j \cap O_j \in \tau_j$, and for $j \in Z$, $(U \cap O_j) \cup \{w_j\} = Q_j \in \tau_j$; so $U$ is open.
    Since $U \cap T \subseteq \{w_\ast\}$, we get $w_\ast \notin \der_\tau(T)$.
\end{proof}

\subsection{The limit model}

Throughout this subsection, we fix the following:
\begin{itemize}
    \item a non-empty set $J$ and an ultrafilter $\U$ on $J$;
    \item for each $j \in J$, a model $\mathfrak M_j = \langle \Sigma_j, \val_j \rangle$ on a topological lexicographic sum
    $\Sigma_j = \Lsum{w \in \langle W_j, \tau_j \rangle}{\langle X_w, \sigma_w \rangle}$ over a scattered space whose summands are $\Lambda$-frames,
    and a point $a_j = (w_j, x_j)$ of $\Sigma_j$.
\end{itemize}
We assume that the base sets $W_j$ are pairwise disjoint.
For an $\LPF$-formula $\varphi$, put
\[Z_\varphi = \{j \in J \mid \mathfrak M_j, a_j \Vdash \varphi\}.\]
For an $\LPF$-formula $\varphi$, the $\LF$-formula $\varphi^{\ddagger}$ is defined by:
$p^\ddagger = p$; $(\cdot)^\ddagger$ commutes with $\neg$, $\vee$ and $\DF$; and $(\DP \chi)^\ddagger = \top$ if $Z_{\DP \chi} \in \U$, and $(\DP \chi)^\ddagger = \bot$ otherwise.
Finally let
\[\Th_\ast = \{\varphi^\ddagger \mid Z_\varphi \in \U\}.\]

For $j \in J$, we write $\varphi^{[w_j]}$ for the $\LF$-formula of \cref{def:SummandModel} computed in $\mathfrak M_j$.
The following lemma says that, for each fixed $\varphi$, this local translation agrees with $\varphi^\ddagger$ for $\U$-almost all $j$.

\begin{lem} \label{lm:LocalGlobal}
    For every $\LPF$-formula $\varphi$, the set $E_\varphi = \{j \in J \mid \varphi^{[w_j]} = \varphi^\ddagger\}$ belongs to $\U$.
\end{lem}

\begin{proof}
    Let $\Phi$ be the finite set of subformulas of $\varphi$ of the form $\DP \chi$.
    Since $\varphi^{[w_j]}$ and $\varphi^\ddagger$ are defined by the same recursion except at formulas of the form $\DP\chi$,
    it suffices to find a set in $\U$ on which $(\DP\chi)^{[w_j]} = (\DP\chi)^\ddagger$ for all $\DP\chi \in \Phi$.

    Fix $\DP\chi \in \Phi$.
    Since $\val_j(\DP\chi)$ is a union of clusters (\cref{lm:BasicSum}(2)) and $a_j \in \cluster{w_j}$,
    \[(\DP\chi)^{[w_j]} = \top \iff \cluster{w_j} \subseteq \val_j(\DP\chi) \iff a_j \in \val_j(\DP\chi) \iff j \in Z_{\DP\chi},\]
    while $(\DP\chi)^\ddagger = \top$ iff $Z_{\DP\chi} \in \U$.
    Let $Z^{\pm}_{\DP\chi}$ be $Z_{\DP \chi}$ if $Z_{\DP\chi} \in \U$, and $J \setminus Z_{\DP \chi}$ otherwise.
    Then $Z^{\pm}_{\DP\chi} \in \U$ because $\U$ is an ultrafilter, and $(\DP\chi)^{[w_j]} = (\DP\chi)^\ddagger$ for every $j \in Z^{\pm}_{\DP\chi}$.

    Since $\Phi$ is finite, $\bigcap_{\DP\chi \in \Phi} Z^{\pm}_{\DP\chi} \in \U$, and this set is included in $E_\varphi$.
\end{proof}

\begin{lem} \label{lm:LimitTheory}
    $\Th_\ast$ is $\Lambda$-consistent.
\end{lem}

\begin{proof}
    Let $\varphi_1^\ddagger, \dots, \varphi_k^\ddagger \in \Th_\ast$ with $Z_{\varphi_1}, \dots, Z_{\varphi_k} \in \U$.
    By \cref{lm:LocalGlobal}, the set $\bigcap_{l} (Z_{\varphi_l} \cap E_{\varphi_l})$ belongs to $\U$; choose $j$ in it.
    Then $\mathfrak M_j, a_j \Vdash \varphi_l$ and $\varphi_l^{[w_j]} = \varphi_l^\ddagger$ for each $l$,
    so by \cref{lm:Cluster}, $x_j$ satisfies $\varphi_1^\ddagger \wedge \dots \wedge \varphi_k^\ddagger$ in the summand model $(\mathfrak M_j)_{w_j}$, whose frame is a $\Lambda$-frame.
    Therefore $\Lambda \nvdash \neg(\varphi_1^\ddagger \wedge \dots \wedge \varphi_k^\ddagger)$.
\end{proof}

By the assumption on $\mathcal C$, there are a space $\mathfrak G_\ast = \langle X_\ast, \sigma_\ast \rangle$ in $\mathcal C$, a valuation $\val_\ast$ on $\mathfrak G_\ast$ and a point $x_\ast \in X_\ast$ such that
$\langle \mathfrak G_\ast, \val_\ast \rangle, x_\ast \Vdash \Th_\ast$.

Intuitively, the limit model below is obtained by gluing the models $\mathfrak M_j$ along the ultrabouquet of their base spaces.
Away from the limit point it looks locally like the models $\mathfrak M_j$:
the points of $O_j$ keep their summands and valuations from $\mathfrak M_j$.
The points $w_j$, on the other hand, are merged into the single limit point $w_\ast$,
over which the summands $X_{w_j}$ of the various $\mathfrak M_j$ would conflict;
we therefore place $\mathfrak G_\ast$ over $w_\ast$, with a valuation realizing the limit theory $\Th_\ast$.

\begin{defn} \label{def:LimitModel}
    Let $\langle W, \tau \rangle$ be the ultrabouquet of $(\langle W_j, \tau_j \rangle, w_j)_{j \in J}$ with respect to $\U$, with the sets $V_j$, $O_j$ and the new point $w_\ast$ as in \cref{def:Ultrabouquet}.
    The \emph{limit model} $\mathfrak M_\U = \langle \Sigma_\U, \val_\U \rangle$ is defined as follows.
    \begin{itemize}
        \item $\Sigma_\U = \Lsum{w \in \langle W, \tau \rangle}{\langle X_w, \sigma_w \rangle}$, where for $w \in O_j$ the summand $\langle X_w, \sigma_w \rangle$ is the one of $\Sigma_j$, and $\langle X_{w_\ast}, \sigma_{w_\ast} \rangle = \mathfrak G_\ast$.
        \item For $w \in O_j$ and $x \in X_w$, $(w, x) \in \val_\U(p)$ iff $(w, x) \in \val_j(p)$; and $(w_\ast, x) \in \val_\U(p)$ iff $x \in \val_\ast(p)$.
    \end{itemize}
\end{defn}

By \cref{lm:UltrabouquetProperties}(3) and \cref{th:Soundness}, $\Sigma_\U$ is a $\GLL$-frame.

\begin{lem}[Agreement lemma] \label{lm:Agreement}
    For every $j \in J$, $w \in O_j$, $x \in X_w$ and every $\LPF$-formula $\varphi$,
    \[\mathfrak M_\U, (w, x) \Vdash \varphi \iff \mathfrak M_j, (w, x) \Vdash \varphi.\]
\end{lem}

\begin{proof}
    By induction on $\varphi$, simultaneously for all $j$, $w$ and $x$.
    The Boolean cases are immediate.
    For $\varphi = \DF \psi$, the clusters over $w$ in $\Sigma_\U$ and $\Sigma_j$ carry the same space,
    and by the induction hypothesis $\val_\U(\psi)_w = \val_j(\psi)_w$; apply \cref{lm:BasicSum}(3).
    For $\varphi = \DP \psi$, put $A = \proj_1(\val_\U(\psi))$ and $A' = \proj_1(\val_j(\psi))$.
    By the induction hypothesis $A \cap O_j = A' \cap O_j$.
    Since $O_j$ is open in both $\tau$ and $\tau_j$ with $\tau{\upharpoonright}O_j = \tau_j{\upharpoonright}O_j$ (\cref{lm:UltrabouquetProperties}(2)), \cref{lm:Locality}(2) gives
    \[w \in \der_\tau(A) \iff w \in \der_{\tau{\upharpoonright}O_j}(A \cap O_j) \iff w \in \der_{\tau_j{\upharpoonright}O_j}(A' \cap O_j) \iff w \in \der_{\tau_j}(A'). \qedhere\]
\end{proof}

\begin{lem}[Limit lemma] \label{lm:Limit}
    \leavevmode
    \begin{enumerate}
        \item For every $\LPF$-formula $\chi$ and every $x \in X_\ast$: $\mathfrak M_\U, (w_\ast, x) \Vdash \DP \chi \iff Z_{\DP\chi} \in \U$.
        \item For every $\LPF$-formula $\varphi$: $\mathfrak M_\U, (w_\ast, x_\ast) \Vdash \varphi \iff Z_\varphi \in \U$.
    \end{enumerate}
\end{lem}

\begin{proof}
    (1) Put $A = \proj_1(\val_\U(\chi))$ and $B_j = \proj_1(\val_j(\chi))$,
    so that $(w_\ast, x) \Vdash \DP \chi$ iff $w_\ast \in \der_\tau(A)$, and $\mathfrak M_j, a_j \Vdash \DP \chi$ iff $w_j \in \der_{\tau_j}(B_j)$.
    By \cref{lm:Agreement}, $A \cap O_j = B_j \cap O_j$.
    Since $V_j$ is an open neighborhood of $w_j$ and $O_j = V_j \setminus \{w_j\}$,
    both equivalences of \cref{lm:Locality}(1) give
    \[w_j \in \der_{\tau_j}(A \cap O_j) \iff w_j \in \der_{\tau_j}(B_j \cap O_j) \iff w_j \in \der_{\tau_j}(B_j) \iff j \in Z_{\DP\chi}.\]
    Now apply \cref{lm:UltrabouquetProperties}(4) with $T = A$.

    (2) By (1), the formula $\varphi^{[w_\ast]}$ computed in $\mathfrak M_\U$ coincides with $\varphi^\ddagger$.
    Moreover, by \cref{def:LimitModel}, the summand model of $\mathfrak M_\U$ at $w_\ast$ is $\langle \mathfrak G_\ast, \val_\ast \rangle$.
    By \cref{lm:Cluster}, $(w_\ast, x_\ast) \Vdash \varphi$ iff $x_\ast \Vdash \varphi^\ddagger$ in $\langle \mathfrak G_\ast, \val_\ast \rangle$.
    If $Z_\varphi \in \U$, then $\varphi^\ddagger \in \Th_\ast$, so $x_\ast \Vdash \varphi^\ddagger$.
    If $Z_\varphi \notin \U$, then $Z_{\neg\varphi} = J \setminus Z_\varphi \in \U$ and $(\neg \varphi)^\ddagger = \neg \varphi^\ddagger \in \Th_\ast$, so $x_\ast \nVdash \varphi^\ddagger$.
\end{proof}

\subsection{Strong completeness}

Let $\Scat$ be the class of scattered spaces.

\begin{thm} \label{th:StrongCompleteness}
    Under the assumptions of this section,
    $\GLL$ is strongly complete with respect to $\Lsum{\Scat}{(\mathcal B \cup \mathcal C)}$.
    That is, every $\GLL$-consistent set of $\LPF$-formulas is satisfied at a point of some model on a frame in this class.
\end{thm}

\begin{proof}
    Let $\Gamma$ be a $\GLL$-consistent set of $\LPF$-formulas, and let $J$ be the set of finite subsets $\Delta$ of $\Gamma$.
    Each $\Delta \in J$ is $\GLL$-consistent.
    By \cref{th:FiniteBase}, there are a model $\mathfrak M_\Delta$ on a topological lexicographic sum of members of $\mathcal B$ over a finite $\GL$-frame,
    which belongs to $\Lsum{\Scat}{\mathcal B}$ by \cref{prop:Alexandroff}(2),
    and a point $a_\Delta$ at which $\bigwedge \Delta$ is true.
    We may assume that the base sets are pairwise disjoint.
    For $\Delta \in J$ let ${\uparrow} \Delta = \{\Delta' \in J \mid \Delta \subseteq \Delta'\}$.
    Since ${\uparrow} \Delta \cap {\uparrow} \Delta' = {\uparrow}(\Delta \cup \Delta')$, these sets have the finite intersection property; let $\U$ be an ultrafilter on $J$ containing all of them.

    Let $\mathfrak M_\U$ be the limit model.
    By \cref{lm:UltrabouquetProperties}(3), its frame belongs to the class
    $\Lsum{\Scat}{(\mathcal B \cup \mathcal C)}$.
    For each $\psi \in \Gamma$, we have $Z_\psi \supseteq {\uparrow}\{\psi\} \in \U$,
    so $\mathfrak M_\U, (w_\ast, x_\ast) \Vdash \psi$ by \cref{lm:Limit}(2).
    Thus $\Gamma$ is satisfied at $(w_\ast, x_\ast)$.
\end{proof}

\begin{rem}
    The class $\mathcal B$ of summands is as small as the root-completeness of $\Lambda$ allows;
    for a Kripke complete $\Lambda$ one may take the rooted $\Lambda$-preorders, and for one with the finite frame property the finite ones.
    The base class $\Scat$, on the other hand, cannot be shrunk in this way, as the base of the limit model is an ultrabouquet.
\end{rem}

\begin{cor} \label{cor:PF}
    Let $\Lambda \supseteq \SF$ be canonical.
    Then $\GLL$ is strongly complete with respect to the class of topological lexicographic sums over scattered spaces whose summands are topological $\Lambda$-frames.
    In particular, $\PF$ is strongly complete with respect to the topological lexicographic sums over scattered spaces whose summands are topological $\SFt$-frames,
    whereas it is not strongly complete with respect to Kripke frames.
\end{cor}

\begin{proof}
    Take $\mathcal B$ to be the class of rooted $\Lambda$-preorders regarded as Alexandroff spaces and $\mathcal C$ to consist of the canonical frame of $\Lambda$ regarded as an Alexandroff space,
    and apply \cref{th:StrongCompleteness,th:Soundness}.
    For $\PF$, recall that $\SFt$ is canonical, and use \cref{prop:NotStrongKripke}.
\end{proof}

The assumption that $\Lambda$ be topologically strongly complete cannot be weakened: it is also necessary.
In the following corollary, the second assumption of this section is not presupposed.

\begin{cor} \label{cor:Optimal}
    Let $\Lambda \supseteq \SF$ be root-complete with respect to some class of rooted spaces that are $\Lambda$-frames, and let $\mathfrak S_\Lambda$ be the class of topological lexicographic sums over scattered spaces whose summands are topological $\Lambda$-frames.
    Then the following are equivalent:
    \begin{enumerate}
        \item $\Lambda$ is topologically strongly complete;
        \item $\GLL$ is strongly complete with respect to $\mathfrak S_\Lambda$.
    \end{enumerate}
\end{cor}

\begin{proof}
    $(1 \Rightarrow 2)$:
    By \cref{th:StrongCompleteness}, $\GLL$ is strongly complete with respect to the class
    $\Lsum{\Scat}{(\mathcal B \cup \mathcal C)}$, which is included in $\mathfrak S_\Lambda$.

    $(2 \Rightarrow 1)$:
    Let $\Delta$ be a $\Lambda$-consistent set of $\LF$-formulas.
    Being root-complete with respect to a class of topological $\Lambda$-frames, $\Lambda$ is in particular complete with respect to it,
    so by \cref{prop:Conservativity}(2) the set $\Delta$ is $\GLL$-consistent, so by (2) it is satisfied at a point $(w, x)$ of a model $\mathfrak M$ on some $\Lsum{w \in \mathfrak F}{\mathfrak G_w} \in \mathfrak S_\Lambda$.
    By \cref{lm:Cluster}, $x$ satisfies $\Delta$ in the summand model $\mathfrak M_w$, whose frame $\mathfrak G_w$ is a topological $\Lambda$-frame.
    Hence $\Lambda$ is strongly complete with respect to the class of topological $\Lambda$-frames.
\end{proof}

\section*{Acknowledgement}
The author is sincerely grateful to Taishi Kurahashi for much valuable advice;
his insights and comments have greatly helped to improve this study.

The author used Claude (Anthropic), a large language model, in preparing this paper:
for checking proofs, for suggesting restructured and simplified arguments, and for improving the English.
All suggestions were examined and verified by the author, who takes full responsibility for the final manuscript.

\bibliographystyle{amsalpha}
\bibliography{reference}

\appendix

\section{Proof of the completeness theorem} \label{Apdx:FFP}

In this appendix we prove \cref{th:FiniteBase}.
The proof generalizes the one for $\PF$ in \cite{KT23}.
Throughout, $\Lambda \supseteq \SF$, and $\mathcal B$ is a class of rooted spaces that are $\Lambda$-frames such that $\Lambda$ is root-complete with respect to $\mathcal B$.

\begin{proof}[Proof of \cref{th:FiniteBase}]
    $(1 \Rightarrow 2)$ follows from \cref{th:Soundness}, since the Alexandroff space of a finite $\GL$-frame is scattered by \cref{prop:Alexandroff}.
    We prove $(2 \Rightarrow 1)$ by contraposition; suppose $\GLL \nvdash \varphi$.
    In this proof ``consistent'' means $\GLL$-consistent,
    and we regard $\BP$ and $\BF$ as primitive and $\Diamond_\alpha$ as an abbreviation of $\neg \Box_\alpha \neg$; the two presentations are interdefinable.

    Let $W_0$ be the set of all maximal consistent sets.
    Let $\Sub(\varphi)$ be the set of subformulas of $\varphi$, and
    \[\Subb(\varphi) = \Sub(\varphi) \cup \{- \psi \mid \psi \in \Sub(\varphi)\} \cup \{\BF \psi, \neg \BF \psi \mid \BP \psi \in \Sub(\varphi)\},\]
    where $-\psi$ is $\chi$ if $\psi$ is of the form $\neg \chi$, and $\neg \psi$ otherwise.
    Then $\Subb(\varphi)$ is finite, and for every $\psi \in \Subb(\varphi)$ we have $-\psi \in \Subb(\varphi)$.
    A consistent $\Gamma \subseteq \Subb(\varphi)$ is \emph{$\varphi$-maximal} if it is maximal among consistent subsets of $\Subb(\varphi)$;
    equivalently, it contains exactly one of $\psi, -\psi$ for each $\psi \in \Subb(\varphi)$.
    Let $W_1$ be the (finite) set of $\varphi$-maximal sets.
    For $x \in W_0$, let $\ul x = x \cap \Subb(\varphi) \in W_1$.

    For $x, x' \in W_0$, let $x \equiv x'$ iff
    (i) $\DF \bigwedge y \in x \Leftrightarrow \DF \bigwedge y \in x'$ for all $y \in W_1$, and
    (ii) $\ul x = \ul{x'}$.
    Then $W_0 / {\equiv}$ is finite; we write $[x]$ for the class of $x$.
    Define the Kripke model $\mc M = \langle W, \accp, \accf, \Vdash \rangle$ by:
    \begin{itemize}
        \item $W = \{([x], y) \mid x \in W_0,\ y \in W_1,\ \DF \bigwedge y \in x\}$;
        \item $([x], y) \accp ([x'], y')$ iff $[x] \accp [x']$, where $[x] \accp [x']$ means:
        \begin{enumerate}
            \item for every $\BP \psi \in \Subb(\varphi)$, if $\BP \psi \in x$ then $\BP \psi \in x'$ and $\BF \psi \in x'$, and
            \item there is $\BP \chi \in \Subb(\varphi)$ with $\BP \chi \notin x$ and $\BP \chi \in x'$;
        \end{enumerate}
        \item $([x], y) \accf ([x'], y')$ iff $[x] = [x']$ and, for every $\BF \psi \in \Subb(\varphi)$, $\BF \psi \in y$ implies $\BF \psi \in y'$;
        \item $([x], y) \Vdash p$ iff $p \in y$.
    \end{itemize}
    Since $\BP\psi \in \Subb(\varphi)$ implies $\BF \psi \in \Subb(\varphi)$, these definitions do not depend on the representatives.
    The relation $\accp$ on $W_0/{\equiv}$ is transitive and irreflexive by its definition, hence it is a finite $\GL$-frame.
    For $x \in W_0$ let $\cluster{[x]} = \{([x], y) \in W\}$.

    \begin{lem} \label{useful}
        If $([x], y) \in W$, $\psi \in \Subb(\varphi)$ and $\BF \psi \in x$, then $\psi \in y$.
    \end{lem}
    \begin{proof}
        Otherwise $-\psi \in y$, and from $\DF \bigwedge y \in x$ and $\BF \psi \in x$ we get $\DF(\psi \wedge -\psi) \in x$, contradicting consistency.
    \end{proof}

    \begin{cl} \label{cl:Clusters}
        \leavevmode
        \begin{enumerate}
            \item For $([x], y) \in W$ and $\BP \psi \in \Subb(\varphi)$, $\BP \psi \in y$ iff $\BP \psi \in x$.
            \item For every $x \in W_0$, $([x], \ul x) \in W$, and it is a root of the preorder $\langle \cluster{[x]}, \accf \rangle$.
        \end{enumerate}
    \end{cl}
    \begin{proof}
        (1) If $\BP\psi \in x$, then $\BF \BP \psi \in x$, so $\BP \psi \in y$ by \cref{useful}.
        If $\BP\psi \notin x$, then $\neg\BP\psi \in x$, and $\BF \neg \BP \psi \in x$ by the axiom $\DP \neg\psi \to \BF \DP \neg\psi$, so $-\BP\psi = \neg\BP\psi \in y$ by \cref{useful}.

        (2) Since $\bigwedge \ul x \in x$ and $\GLL \vdash \bigwedge \ul x \to \DF \bigwedge \ul x$, we have $([x], \ul x) \in W$.
        If $([x], y) \in W$ and $\BF \psi \in \ul x$, then $\BF \BF \psi \in x$, so $\BF \psi \in y$ by \cref{useful}.
    \end{proof}

    By \cref{cl:Clusters}(2), each $\cluster{[x]}$ is non-empty, and
    $\langle W, \accp, \accf \rangle$ is the Kripke lexicographic sum of the preorders $\langle \cluster{[x]}, \accf \rangle$ over $\langle W_0/{\equiv}, \accp \rangle$.

    \begin{cl}[Truth lemma] \label{claim_tl}
        For every $\psi \in \Subb(\varphi)$ and $([x], y) \in W$: $([x], y) \Vdash \psi$ iff $\psi \in y$.
    \end{cl}
    \begin{proof}
        By induction on $\psi$; the Boolean cases are routine.

        \smallskip\noindent
        \emph{Case $\psi = \BP \chi$.}
        $(\Leftarrow)$:
        Suppose $\BP \chi \in y$; then $\BP \chi \in x$ by \cref{cl:Clusters}(1).
        If $([x], y) \accp ([x'], u)$, then $\BF \chi \in x'$, so $\chi \in u$ by \cref{useful}, and $([x'], u) \Vdash \chi$ by the induction hypothesis.

        $(\Rightarrow)$:
        Suppose $\BP \chi \notin y$, so $\BP \chi \notin x$ by \cref{cl:Clusters}(1). Let
        \[\Gamma = \{\BP \eta, \BF \eta \mid \BP \eta \in \ul x\} \cup \{\BP \chi, -\chi\}.\]
        If $\Gamma$ were inconsistent, then $\GLL \vdash \bigwedge_{\BP \eta \in \ul x}(\BP \eta \wedge \BF \eta) \to (\BP \chi \to \chi)$.
        Applying necessitation and $\mathbf K$ for $\BP$, and using $\GLL \vdash \BP \eta \to \BP\BP\eta \wedge \BP \BF \eta$ and the L\"ob axiom,
        we would get $\GLL \vdash \bigwedge_{\BP \eta \in \ul x} \BP \eta \to \BP \chi$, hence $\BP \chi \in x$, a contradiction.
        So $\Gamma$ extends to some $x' \in W_0$.
        Then $[x] \accp [x']$, witnessed in condition 2 by $\BP\chi$.
        Moreover $([x'], \ul{x'}) \in W$ and $\chi \notin \ul{x'}$, so $([x'], \ul{x'}) \nVdash \chi$ by the induction hypothesis.
        Hence $([x], y) \nVdash \BP \chi$.

        \smallskip\noindent
        \emph{Case $\psi = \BF \chi$.}
        $(\Leftarrow)$:
        If $\BF \chi \in y$ and $([x], y) \accf ([x], z)$, then $\BF \chi \in z$, so $\chi \in z$ by the $\varphi$-maximality of $z$ and $\GLL \vdash \BF \chi \to \chi$; apply the induction hypothesis.

        $(\Rightarrow)$:
        Suppose $\BF \chi \notin y$, so $\neg \BF \chi \in y$.
        Let $\Gamma = \{\BF \eta \mid \BF \eta \in y\} \cup \{-\chi\}$ and $\gamma = \bigwedge_{\BF\eta \in y} \BF \eta$.
        Suppose $\BF \neg \bigwedge \Gamma \in x$, i.e.\ $\BF(\gamma \to \chi) \in x$.
        Since $\GLL \vdash \BF(\gamma \to \chi) \to \BF(\BF\gamma \to \BF\chi)$ by $\mathbf K$ and $\mathbf 4$, and $\GLL \vdash \gamma \to \BF\gamma$,
        we get $\BF(\gamma \to \BF \chi) \in x$, hence $\BF(\bigwedge y \to \BF\chi) \in x$.
        As $\neg \BF\chi \in y$, this yields $\BF \neg \bigwedge y \in x$, contradicting $\DF \bigwedge y \in x$.
        Thus $\DF \bigwedge \Gamma \in x$.
        Since $\bigwedge \Gamma$ is provably equivalent in $\GLL$ to the disjunction of $\bigwedge z$ over the $z \in W_1$ with $\Gamma \subseteq z$,
        and $\DF$ distributes over finite disjunctions, the maximality of $x$ gives such a $z$ with $\DF \bigwedge z \in x$.
        Then $([x], z) \in W$, $([x], y) \accf ([x], z)$, and $\chi \notin z$; by the induction hypothesis $([x], y) \nVdash \BF \chi$.
    \end{proof}

    Since $\{-\varphi\}$ is consistent, fix $w \in W_0$ with $-\varphi \in w$.
    Then $\varphi \notin \ul w$, so $([w], \ul w) \nVdash \varphi$ by \cref{claim_tl}.

    The clusters $\cluster{[x]}$ need not be $\Lambda$-frames, so we replace them.
    For each $\BP\chi \in \Subb(\varphi)$ take a fresh propositional variable $q_\chi$, and define the translation $\dagger$ from $\Subb(\varphi)$ to $\LF$-formulas by
    $p^\dagger = p$, letting $\dagger$ commute with the Boolean connectives and $\BF$, and putting $(\BP\chi)^\dagger = q_\chi$.
    For $x \in W_0$, let
    \[\Th^\dagger_{[x]} = \{\psi^\dagger \mid \psi \in \ul x\} \cup \{q_\chi \to \BF q_\chi,\ \neg q_\chi \to \BF \neg q_\chi \mid \BP\chi \in \Subb(\varphi)\}.\]

    \begin{cl} \label{cl:ThConsistent}
        $\Th^\dagger_{[x]}$ is $\Lambda$-consistent.
    \end{cl}
    \begin{proof}
        Suppose $\Lambda \vdash \neg \bigwedge \Th^\dagger_{[x]}$.
        Substituting $\BP\chi$ for $q_\chi$ yields a theorem of $\GLL$ (as $\GLL$ contains $\Lambda$ for $\BF$ and is closed under substitution).
        This substitution turns $\psi^\dagger$ back into $\psi$, and turns the remaining conjuncts into instances of the axioms
        $\BP\chi \to \BF\BP\chi$ and $\DP\neg\chi \to \BF\DP\neg\chi$.
        Hence $\GLL \vdash \neg \bigwedge \ul x$, contradicting the consistency of $x$.
    \end{proof}

    Since $\Th^\dagger_{[x]}$ is finite and $\Lambda$ is root-complete with respect to $\mathcal B$,
    for each $[x]$ there are a space $\mathfrak G^\ast_{[x]} = \langle \cluster{[x]}^\ast, \sigma^\ast_{[x]} \rangle$ in $\mathcal B$,
    a root $r_{[x]}$ of it and a valuation $\Vdash^\ast_{[x]}$ such that $r_{[x]} \Vdash^\ast_{[x]} \Th^\dagger_{[x]}$.
    We may assume the sets $\cluster{[x]}^\ast$ are pairwise disjoint,
    and we accordingly identify the point $([x], a)$ of the lexicographic sum below with $a$.
    Let $\mc M^\ast$ be the model on the topological lexicographic sum
    $\Lsum{[x] \in \langle W_0/{\equiv}, \accp \rangle}{\mathfrak G^\ast_{[x]}}$,
    taken over the Alexandroff space of the finite $\GL$-frame $\langle W_0/{\equiv}, \accp \rangle$,
    in which $a \in \cluster{[x]}^\ast$ satisfies $p$ iff $a \Vdash^\ast_{[x]} p$.
    We write $\Vdash^\ast$ for truth in $\mc M^\ast$; by \cref{lm:Cluster}, for $\LF$-formulas, truth at $a \in \cluster{[x]}^\ast$ in $\mc M^\ast$ coincides with truth in $\mathfrak G^\ast_{[x]}$.

    \begin{cl} \label{claim_transform}
        For every $\psi \in \Subb(\varphi)$ and every $a \in \cluster{[x]}^\ast$: $a \Vdash^\ast \psi \leftrightarrow \psi^\dagger$.
    \end{cl}
    \begin{proof}
        By induction on $\psi$.
        Since $\dagger$ commutes with the Boolean connectives and $\BF$, and $\BF$ acts inside clusters,
        it suffices to show $a \Vdash^\ast \BP \chi$ iff $a \Vdash^\ast q_\chi$, assuming the claim for $\chi$.
        Note that $\BF \chi, \neg\BF\chi \in \Subb(\varphi)$.

        $(\Rightarrow)$:
        Suppose $a \Vdash^\ast \BP\chi$.
        Let $[x] \accp [x']$; then every $b \in \cluster{[x']}^\ast$ satisfies $\chi$, hence $\chi^\dagger$, by the induction hypothesis.
        So $r_{[x']} \Vdash^\ast (\BF\chi)^\dagger$.
        Since $\Th^\dagger_{[x']}$ contains $(\BF\chi)^\dagger$ or $(\neg\BF\chi)^\dagger$, it must contain the former, so $\BF\chi \in \ul{x'}$.
        By \cref{useful}, $\chi \in u$ for all $([x'], u) \in W$, and by \cref{claim_tl} all these points satisfy $\chi$.
        Hence $([x], \ul x) \Vdash \BP \chi$, so $\BP \chi \in \ul x$ by \cref{claim_tl}, and $q_\chi \in \Th^\dagger_{[x]}$.
        Together with $q_\chi \to \BF q_\chi \in \Th^\dagger_{[x]}$, we get $r_{[x]} \Vdash^\ast \BF q_\chi$, and since $r_{[x]}$ is a root, $a \Vdash^\ast q_\chi$.

        $(\Leftarrow)$:
        Suppose $a \nVdash^\ast \BP\chi$.
        Then there are $[x']$ with $[x] \accp [x']$ and $b \in \cluster{[x']}^\ast$ with $b \nVdash^\ast \chi$, hence $b \nVdash^\ast \chi^\dagger$.
        So $r_{[x']} \nVdash^\ast (\BF\chi)^\dagger$, which forces $\neg\BF\chi \in \ul{x'}$, i.e.\ $([x'], \ul{x'}) \nVdash \BF\chi$.
        Hence some point of $\cluster{[x']}$ refutes $\chi$ in $\mc M$, and it is an $\accp$-successor of $([x], \ul x)$.
        Hence $\BP\chi \notin \ul x$, so $\neg q_\chi \in \Th^\dagger_{[x]}$; with $\neg q_\chi \to \BF\neg q_\chi$ we conclude $a \nVdash^\ast q_\chi$.
    \end{proof}

    Since $-\varphi \in \ul w$, we have $(-\varphi)^\dagger \in \Th^\dagger_{[w]}$, so $r_{[w]} \nVdash^\ast \varphi^\dagger$ and, by \cref{claim_transform}, $r_{[w]} \nVdash^\ast \varphi$.
    The frame of $\mc M^\ast$ is a topological lexicographic sum of members of $\mathcal B$ over the finite $\GL$-frame $\langle W_0/{\equiv}, \accp \rangle$, which completes the proof.
\end{proof}

\end{document}